\documentclass[11pt,a4paper]{article}

\usepackage[T1]{fontenc}
\usepackage[utf8]{inputenc}
\usepackage{lmodern}
\usepackage{microtype}
\usepackage{amsmath,amssymb,amsthm,mathtools}
\usepackage{booktabs}
\usepackage{array}
\usepackage{enumitem}
\usepackage{geometry}
\usepackage{indentfirst} 
\usepackage{xcolor}
\usepackage[hidelinks,final,backref=page,hyperindex]{hyperref}

\allowdisplaybreaks
\hypersetup{pdftitle={Jarosz Constants of Complex Banach Spaces and Sharp Weighted Polarization on the Circle},pdfauthor={Haiying Li, Yijia Zhao and Yongjin Li}}
\numberwithin{equation}{section}

\newtheorem{theorem}{Theorem}[section]
\newtheorem{proposition}[theorem]{Proposition}
\newtheorem{lemma}[theorem]{Lemma}
\newtheorem{corollary}[theorem]{Corollary}
\theoremstyle{definition}

\theoremstyle{remark}
\newtheorem{remark}[theorem]{Remark}

\DeclareMathOperator{\RealPart}{Re}
\newcommand{\iu}{\mathrm{i}}
\newcommand{\T}{{\mathbb T}}
\let\C\relax
\newcommand{\C}{{\mathbb C}}
\newcommand{\PP}{{\mathcal P}}
\newcommand{\CNJ}{C_{\mathrm{NJ}}}

\newcommand{\ProofStep}[2]{\noindent\textcolor{black}{\textbf{Step~#1. #2}}\par\nobreak\smallskip}
\newcommand{\ProofCase}[2]{\noindent\textcolor{black}{\textbf{Case~#1. #2}}\par\nobreak\smallskip}
\newcommand{\ProofSubheading}[1]{\noindent\textcolor{black}{\textbf{#1}}\par\nobreak}

\title{\textbf{Jarosz Constants of Complex Banach Spaces\\
and Sharp Weighted Polarization on the Circle}}

\author{Haiying Li, Yijia Zhao\\[2mm]
\small  School of Mathematics and Statistics,\\
\small  Henan Normal University,\\
\small  Xinxiang 453007, China\\
\small \texttt{lihaiying@htu.edu.cn (Haiying Li); zhaoyijia20259@stu.htu.edu.cn (Yijia Zhao)}\\[2mm]
Yongjin Li\\[2mm]
\small Department of Mathematics, Sun Yat-sen University,\\
\small Guangzhou 510275, Guangdong, China\\
\small \texttt{stslyj@mail.sysu.edu.cn}}
\date{}

\begin{document}
\maketitle

\begin{abstract}
For $1\le p<\infty$, we express the Jarosz constants of $\ell_p$-sums of $n\ge2$ nonzero complex Hilbert spaces in terms of weighted polarization on the unit circle. For an integer $k\ge2$, the $\ell_{2k}$-sum of $k$ such spaces satisfies $\mu^{2k}=\binom{2k}{k}-2$. With the exponent fixed at $2k$, adding one nonzero summand increases $\mu^{2k}$ by exactly $2$. For real signed measures of mass one supported on at most $k$ points, we give a sharp upper bound for the minimum and a sharp lower bound for the maximum of the potential with kernel $|z-w|^{2k}$. Equality in either bound characterizes the uniform measure on the vertices of a regular $k$-gon. For fixed $k\ge3$, we establish quantitative stability for probability measures. We also compute the least distortion of sampling on $\operatorname{span}\{1,z\}\subset L^{2k}(\T)$ with at most $k$ nodes and positive weights. When $p$ is not an even integer, we bound the $1$-Wasserstein distance of any probability measure to normalized Haar measure by a constant times the smaller of the two one-sided deviations of its $|z-w|^p$ potential from the mean, raised to the optimal exponent $1/(p+1)$. For the uniform measure on a regular $n$-gon, the Wasserstein distance in the geodesic metric is $\pi/(2n)$ and both deviations have order $n^{-(p+1)}$. The gap to the limiting constant has the same order for $\lambda$ when $p<2$ and for $\mu$ when $p>2$.
\end{abstract}


\medskip
{\small\noindent\textbf{2020 Mathematics Subject Classification.}
Primary 46B20, 42A16; Secondary 46E30, 65D32.\par}

\section{Introduction}
Throughout, $X$ is a nonzero complex Banach space, $S_X$ is its unit sphere, and $\T=\{z\in\C:|z|=1\}$. Hilbert-space inner products are linear in the first variable and conjugate-linear in the second. Jarosz \cite[p.~297]{Jar} defined
\begin{equation}\label{eq:def}
 \lambda(X)=\inf_{x,y\in S_X}\max_{\zeta\in\T}\|x+\zeta y\|,
 \qquad
 \mu(X)=\sup_{x,y\in S_X}\min_{\zeta\in\T}\|x+\zeta y\|.
\end{equation}

Jarosz related the endpoint values of $\lambda$ and $\mu$ to two-dimensional subspaces whose Banach--Mazur distances to $\ell_\infty^2$ and $\ell_1^2$, respectively, can be made arbitrarily close to one. He also computed $\lambda=\mu=\sqrt2$ for Hilbert spaces of complex dimension at least two \cite[pp.~297--298]{Jar}. The constant $\lambda$ later appeared in Banach--Stone theorems of Cidral, Galego and Rinc\'on-Villamizar \cite{CGR} and of Rondo\v{s} and Spurn\'y \cite{RS}. We study how the two constants depend on the number of summands and when their defining extrema are attained.

The dependence on the number of summands is illustrated by
\[
 \mu(\ell_6^3)^6=18,\qquad \mu(\ell_6^4)^6=20 .
\]
Indeed, let $\omega=e^{2\pi \iu /3}$. The vectors $x=3^{-1/6}(1,1,1)$ and $y=-3^{-1/6}(1,\bar\omega,\bar\omega^2)$ satisfy $\|x+e^{\iu t}y\|_6^6=20-2\cos(3t)$. The challenge is to bound the phase minimum from above for arbitrary unit pairs. More generally, if $k\ge2$ and $H_1,\dots,H_k$ are nonzero complex Hilbert spaces, we obtain
\begin{equation}\label{eq:intro}
 \mu\big((H_1\oplus\cdots\oplus H_k)_{2k}\big)^{2k}=\binom{2k}{k}-2 .
\end{equation}
For $k\ge3$, Corollary~\ref{cor:sharpblock} characterizes all unit pairs attaining $\mu$ in this $k$-summand case. With $k+1$ or more summands, $\mu^{2k}=\binom{2k}{k}$. At the threshold $n=k+1$, Proposition~\ref{prop:even} identifies the unique extremal measure up to rotation.

Theorem~\ref{th:blocks} reduces the calculation to the circle potential
$P_\nu(t)=\int_\T |1-e^{\iu t}\bar z|^p\,d\nu(z)$, where $\nu$ is a probability measure on $\T$, $t\in\mathbb R$, and $\bar z$ is the complex conjugate of $z$. Since $|1-e^{\iu t}\bar z|=|e^{\iu t}-z|$ on $\T$, equal weights give the normalized sum of powers of distances studied in \cite{NR,Stol}. The optimization is over probability measures supported on at most $n$ points, where $n$ is the number of summands. At $p=2k$ the mean of the potential is $B_k=\binom{2k}{k}$. For measures supported on at most $k$ points, the minimum is at most $B_k-2$ and the maximum is at least $B_k+2$. Both bounds follow from a polynomial that vanishes at the nodes and a factorization of a nonnegative trigonometric polynomial. Equality in either bound characterizes the uniform measure on the vertices of a regular $k$-gon. For fixed $k\ge3$ and sufficiently small $\varepsilon>0$, a probability measure on at most $k$ points within $\varepsilon$ of either bound has node and weight errors bounded by $O_k(\sqrt\varepsilon)$ after rotation and relabeling. The two bounds also determine the least distortion of weighted sampling on the span of $1$ and $z$ with at most $k$ nodes and positive weights.

Nikolov and Rafailov \cite[Theorem 1.1]{NR} solved the equal-weight three-point minimax problem for positive exponents. At the sixth power their unnormalized value $2+2^6$ gives $22$ after division by three. Their Theorem~1.2 treats evaluation for a prescribed regular polygon. Related questions include $\ell_p$-polarization of vector systems \cite{AN} and bounds on potentials under weighted spherical design conditions \cite{Weighted}. Theorem~\ref{th:diagonal} allows arbitrary nodes up to the support-size bound and real weights of either sign, subject to total mass one. Its equality characterization applies throughout this class.

If $1\le p<\infty$ and $p$ is not an even integer, the Fourier coefficients of $|1-e^{\iu t}|^p$ are all nonzero. Theorem~\ref{th:inverse} bounds the $1$-Wasserstein distance to normalized Haar measure by a constant times the smaller of the two one-sided deviations of $P_\nu$ raised to the power $1/(p+1)$. Regular $n$-gons show why this exponent cannot be increased. With geodesic distance measured in radians, the Wasserstein distance from the uniform measure on a regular $n$-gon to Haar measure is $\pi/(2n)$ and both deviations are of order $n^{-(p+1)}$. The same Fourier argument gives a lower bound for the error of every $n$-point rule, with freely chosen nodes and positive weights.

The moment computation in Proposition~\ref{prop:even} gives the exact even-exponent threshold. For exponents other than even integers, Theorem~\ref{th:att} characterizes the pairs attaining $b_p$ in terms of almost-everywhere collinearity, equality of the pointwise norms almost everywhere and a Haar-distributed phase. This explains why $b_p$ is attained in $L^p[0,1]$ but is unattained in $\ell_p$ for these exponents. Corollary~\ref{cor:analytic} gives a direct application to the scalar Hardy space using analytic polynomials. The final sections compare $\lambda,\mu$ with the classical geometric constants and describe their endpoint values and attainment in spaces of continuous functions.
\section{Direct sums of Hilbert spaces and weighted circle potentials}

Let $H_1,\ldots,H_n$ be nonzero complex Hilbert spaces, $n\ge2$, of arbitrary dimensions. For $1\le p\le\infty$, write $X_{p,n}=(H_1\oplus\cdots\oplus H_n)_p$, with the usual $\ell_p$ norm of the vector of component norms. Unless otherwise specified, the potentials below are defined for $1\le p<\infty$. Let $\PP_n$ be the set of probability measures on $\T$ supported on at most $n$ points. Define
\[
 k_p(\theta)=|1-e^{\iu \theta}|^p,\qquad
 P_\nu(\theta)=\int_\T |1-e^{\iu \theta}\bar z|^p\,d\nu(z).
\]
Let $m$ be normalized Haar measure on $\T$, given in angular coordinates by $dm=d\theta/(2\pi)$. Let $\Gamma$ denote the Euler gamma function, given for $s>0$ by $\Gamma(s)=\int_0^\infty u^{s-1}e^{-u}\,du$ \cite[(5.2.1)]{DLMF}. For a probability measure $\nu$, rotation invariance and Fubini's theorem give the common mean of $P_\nu$
\begin{equation}\label{eq:bp}
 b_p^p=\int_\T |1-z|^p\,dm(z)
 =\frac{2^p\Gamma((p+1)/2)}{\sqrt\pi\,\Gamma(1+p/2)} .
\end{equation}
Since $|1-e^{\iu\theta}|=2|\sin(\theta/2)|$, the circle integral equals
$(2^{p+1}/\pi)\int_0^{\pi/2}\sin^p u\,du$. Apply the beta integral \cite[(5.12.1)--(5.12.2)]{DLMF} with $a=(p+1)/2$ and $b=1/2$, and use $\Gamma(1/2)=\sqrt\pi$.

\begin{theorem}\label{th:blocks}
For $1\le p<\infty$, replacing each scalar coordinate in $\ell_p^n$ by $H_j$ preserves both Jarosz constants. More precisely,
\begin{alignat}{3}
 \lambda(X_{p,n})^p&=\min_{\nu\in\PP_n}\max_\theta P_\nu(\theta),\qquad&
 \mu(X_{p,n})^p&=2 &&\quad(1\le p\le2),\label{eq:low}\\
 \lambda(X_{p,n})^p&=2,&
 \mu(X_{p,n})^p&=\max_{\nu\in\PP_n}\min_\theta P_\nu(\theta)
 &&\quad(2\le p<\infty).\label{eq:high}
\end{alignat}
In particular, both constants are attained, possibly by different pairs, in the same isometric copy of $\ell_p^n$, obtained by choosing one line in each summand.
\end{theorem}
\begin{proof}
\addtolength{\abovedisplayskip}{-1.5pt}
\addtolength{\belowdisplayskip}{-1.5pt}
\addtolength{\belowdisplayshortskip}{-0.75pt}
Let $x=(x_1,\ldots,x_n)$ and $y=(y_1,\ldots,y_n)$ be arbitrary unit vectors in $X_{p,n}$. Thus
\[
 \sum_{j=1}^n\|x_j\|_{H_j}^p=1,\qquad
 \sum_{j=1}^n\|y_j\|_{H_j}^p=1.
\]

Put
\[
 a_j=\|x_j\|_{H_j},\qquad b_j=\|y_j\|_{H_j},\qquad
 w_j=\frac{a_j^p+b_j^p}{2}.
\]
Since $x$ and $y$ are unit vectors,
\[
 \sum_{j=1}^n w_j=\tfrac12\Big(\sum_j a_j^p+\sum_j b_j^p\Big)=1.
\]
We discard indices with $w_j=0$, since both coordinates vanish there.

The inner product is linear in the first variable and conjugate-linear in the second.
Put $q_j=\langle x_j,y_j\rangle_{H_j}$. If $q_j\ne0$, choose
$e^{\iu\phi_j}=q_j/|q_j|$. If $q_j=0$, choose $\phi_j$ arbitrarily.
For every $\theta\in\mathbb R$,
\begin{align*}
 \|x_j+e^{\iu\theta}y_j\|_{H_j}^2
 &=\langle x_j+e^{\iu\theta}y_j,x_j+e^{\iu\theta}y_j\rangle_{H_j}\\
 &=a_j^2+b_j^2+2\RealPart\!\big(e^{-\iu\theta}q_j\big)\\
 &=a_j^2+b_j^2+2|q_j|\cos(\theta-\phi_j).
\end{align*}
Define $h_j=2|q_j|/(a_j^2+b_j^2)\in[0,1]$, where the bound follows from
$2|q_j|\le 2a_jb_j\le a_j^2+b_j^2$. The squared norm and, on raising it to the power $p/2$, the $p$-th power of the norm are
\begin{align*}
 \|x_j+e^{\iu\theta}y_j\|_{H_j}^2
 &=(a_j^2+b_j^2)[1+h_j\cos(\theta-\phi_j)],\\
 \|x_j+e^{\iu\theta}y_j\|_{H_j}^p
 &=(a_j^2+b_j^2)^{p/2}[1+h_j\cos(\theta-\phi_j)]^{p/2}.
\end{align*}

\medskip
\indent\ProofStep{1}{Coordinate estimates by Jensen's inequality.}
The map $t\mapsto t^{p/2}$ on $[0,\infty)$ is concave for $1\le p\le2$
and convex for $2\le p<\infty$. Applying Jensen's inequality to the
two numbers $a_j^2$ and $b_j^2$ with equal weights gives
\[
 \begin{aligned}
 (a_j^2+b_j^2)^{p/2}&\ge 2^{p/2}w_j &&(1\le p\le2),\\
 (a_j^2+b_j^2)^{p/2}&\le 2^{p/2}w_j &&(2\le p<\infty).
 \end{aligned}
\]
Set $\psi_j=\phi_j+\pi$ modulo $2\pi$. Then
$\cos(\theta-\phi_j)=-\cos(\theta-\psi_j)$, so
$1+h_j\cos(\theta-\phi_j)=1-h_j\cos(\theta-\psi_j)$. Also,
\[
 |1-e^{\iu(\theta-\psi_j)}|^p
 =[2-2\cos(\theta-\psi_j)]^{p/2}
 =2^{p/2}[1-\cos(\theta-\psi_j)]^{p/2}.
\]
For $1\le p\le2$ and fixed $\theta$, apply concavity with weights
$1-h_j$ and $h_j$ to the numbers $1$ and $1-\cos(\theta-\psi_j)$. This gives
\[
 [1-h_j\cos(\theta-\psi_j)]^{p/2}
 \ge (1-h_j)+h_j[1-\cos(\theta-\psi_j)]^{p/2}.
\]
Multiplying by $(a_j^2+b_j^2)^{p/2}$ and using its lower bound above, we obtain
\begin{align*}
 \|x_j+e^{\iu\theta}y_j\|_{H_j}^p
 &\ge 2^{p/2}w_j\big[(1-h_j)+h_j[1-\cos(\theta-\psi_j)]^{p/2}\big]\\
 &=w_j\big[(1-h_j)2^{p/2}+h_j|1-e^{\iu(\theta-\psi_j)}|^p\big].
\end{align*}
For $2\le p<\infty$, both inequalities reverse, giving
\[
 \|x_j+e^{\iu\theta}y_j\|_{H_j}^p
 \le w_j\big[(1-h_j)2^{p/2}+h_j|1-e^{\iu(\theta-\psi_j)}|^p\big].
\]

Put $h=\sum_j w_jh_j\in[0,1]$ and $c=2^{p/2}$. If $h>0$, define the probability measure
\[
 \nu=\frac1h\sum_j w_jh_j\,\delta_{e^{\iu\psi_j}}\in\PP_n.
\]
It follows that
\[
 \sum_j w_jh_j|1-e^{\iu(\theta-\psi_j)}|^p
 =h\int_\T |1-e^{\iu\theta}\bar z|^p\,d\nu(z)
 =hP_\nu(\theta).
\]
Summing over the coordinates gives
\[
 \begin{aligned}
 \sum_j\|x_j+e^{\iu\theta}y_j\|_{H_j}^p
 &\ge (1-h)c+hP_\nu(\theta) &&(1\le p\le2),\\
 \sum_j\|x_j+e^{\iu\theta}y_j\|_{H_j}^p
 &\le (1-h)c+hP_\nu(\theta) &&(2\le p<\infty).
 \end{aligned}
\]
If $h=0$, then $h_j=0$ for each retained index. The same inequalities hold with the constant $c$ on the right, without defining $\nu$. The phase norm in $X_{p,n}$ satisfies
\[
 F(\theta)=\|x+e^{\iu\theta}y\|_{X_{p,n}}^p
 =\sum_j\|x_j+e^{\iu\theta}y_j\|_{H_j}^p.
\]

\medskip
\indent\begingroup\samepage
\ProofStep{2}{Disjoint supports, phase averages, and the potential bounds.}
By \eqref{eq:def}, the $p$-th powers of the Jarosz constants are
\[
 \lambda(X_{p,n})^p=\inf_{x,y\in S_{X_{p,n}}}\max_\theta F(\theta),\qquad
 \mu(X_{p,n})^p=\sup_{x,y\in S_{X_{p,n}}}\min_\theta F(\theta).
\]

\smallskip
\indent\ProofSubheading{Disjoint supports and phase averages.}
Take unit vectors supported in two distinct summands, which exist since $n\ge2$.
For this pair, each coordinate has $x_j=0$ or $y_j=0$, and for every $\theta$,
\[
 F(\theta)=\sum_j\big(\|x_j\|_{H_j}^p+\|y_j\|_{H_j}^p\big)=2.
\]
Hence $\lambda(X_{p,n})^p\le2$ and $\mu(X_{p,n})^p\ge2$.\par
\endgroup

For an arbitrary unit pair, the average of $\cos(\theta-\phi_j)$ under $m$ is zero.
For $1\le p\le2$, Jensen's inequality in $\theta$ gives
\[
 \int \|x_j+e^{\iu\theta}y_j\|_{H_j}^p\,dm(\theta)
 \le (a_j^2+b_j^2)^{p/2}\le a_j^p+b_j^p.
\]
For the last inequality, divide by $(a_j^2+b_j^2)^{p/2}$ and use
$t^{p/2}\ge t$ on $[0,1]$ for the two ratios
$a_j^2/(a_j^2+b_j^2)$ and $b_j^2/(a_j^2+b_j^2)$.
Both inequalities reverse when $p\ge2$.
After summing, $\min_\theta F(\theta)\le\int F\,dm\le2$ for $p\le2$, and
$\max_\theta F(\theta)\ge\int F\,dm\ge2$ for $p\ge2$.
Together with the disjoint-support pair this proves
\[
 \mu(X_{p,n})^p=2\quad(1\le p\le2),\qquad
 \lambda(X_{p,n})^p=2\quad(2\le p<\infty).
\]

\smallskip
\indent\ProofSubheading{Bounds from the convex combination.}
Set $\nu_0=\frac12\delta_1+\frac12\delta_{-1}\in\PP_n$. Its potential is
\[
 P_{\nu_0}(\theta)=\tfrac12\big(|1-e^{\iu\theta}|^p+|1+e^{\iu\theta}|^p\big).
\]
The two squared moduli inside this expression sum to $4$ and are both $2$ at $\theta=\pi/2$.
Concavity for $p\le2$ and convexity for $p\ge2$ therefore give
\[
 \max_\theta P_{\nu_0}(\theta)=c\quad(p\le2),\qquad
 \min_\theta P_{\nu_0}(\theta)=c\quad(p\ge2).
\]
Put
\[
 m_p=\inf_{\nu\in\PP_n}\max_\theta P_\nu(\theta),\qquad
 M_p=\sup_{\nu\in\PP_n}\min_\theta P_\nu(\theta).
\]
Testing $\nu_0$ gives $m_p\le c$ when $p\le2$ and $M_p\ge c$ when $p\ge2$.
Using Step~1, for $h>0$ we now have
\[
 \begin{aligned}
 \max_\theta F(\theta)&\ge (1-h)c+h\max_\theta P_\nu(\theta)\ge m_p
   &&(p\le2),\\
 \min_\theta F(\theta)&\le (1-h)c+h\min_\theta P_\nu(\theta)\le M_p
   &&(p\ge2).
 \end{aligned}
\]
For $h=0$ the bounds follow directly from the comparison with $c$.
Taking the infimum and supremum over unit pairs gives
$\lambda(X_{p,n})^p\ge m_p$ for $p\le2$ and $\mu(X_{p,n})^p\le M_p$ for $p\ge2$.

\medskip
\indent\ProofStep{3}{Reverse construction and attainment.}
Let $\nu\in\PP_n$. Write $\nu=\sum_{j=1}^n w_j\delta_{z_j}$ with $z_j\in\T$,
$w_j\ge0$, and $\sum_j w_j=1$, padding with zero weights if necessary.
Choose an arbitrary unit vector $e_j\in H_j$ for each $j$ and put
\[
 x_j=w_j^{1/p}e_j,\qquad y_j=-\bar z_j\,w_j^{1/p}e_j.
\]
Since $|z_j|=1$, both $\sum_j\|x_j\|_{H_j}^p$ and $\sum_j\|y_j\|_{H_j}^p$ equal $\sum_j w_j=1$.
For every $\theta$ we have
\begin{align*}
 \|x_j+e^{\iu\theta}y_j\|_{H_j}^p
 &=\|w_j^{1/p}e_j-e^{\iu\theta}\bar z_jw_j^{1/p}e_j\|_{H_j}^p\\
 &=w_j|1-e^{\iu\theta}\bar z_j|^p.
\end{align*}
Summing gives $F(\theta)=P_\nu(\theta)$, so this pair realizes both
$\max_\theta P_\nu(\theta)$ and $\min_\theta P_\nu(\theta)$ as phase extrema.
Taking the infimum and supremum over $\PP_n$ gives
$\lambda(X_{p,n})^p\le m_p$ and $\mu(X_{p,n})^p\ge M_p$.
Combining with Step~2 proves the respective equalities
$\lambda(X_{p,n})^p=m_p$ for $p\le2$ and $\mu(X_{p,n})^p=M_p$ for $p\ge2$.

\smallskip
\indent\ProofSubheading{Attainment of the extrema.}
The weights lie in the closed simplex and $(z_1,\ldots,z_n)$ lies in the compact space $\T^n$.
The potential depends continuously on these parameters in the uniform norm, by joint continuity on the compact product with the phase circle.
Its maximum and minimum change by at most the uniform change in the potential.
Thus $m_p$ and $M_p$ are attained, giving the minimum and maximum in \eqref{eq:low} and \eqref{eq:high}, respectively.
The constructed pair lies in the sum of the lines $\C e_j$.
The pair on distinct summands in Step~2 can also be chosen on these lines.
They therefore realize both constants on an isometric copy of $\ell_p^n$.
\end{proof}

\begin{corollary}\label{cor:planes}
For two nonzero complex Hilbert summands, the ordered pair $(\lambda,\mu)$ is
\[
 \begin{cases}
 (\sqrt2,2^{1/p}),&1\le p\le2,\\
 (2^{1/p},\sqrt2),&2\le p<\infty .
 \end{cases}
\]
\end{corollary}
\begin{proof}
\begingroup
Write an arbitrary $\nu\in\PP_2$ as
\[
 \nu=w_1\delta_{z_1}+w_2\delta_{z_2},\qquad
 w_1,w_2\ge0,\quad w_1+w_2=1,\quad z_1,z_2\in\T .
\]
If $\nu$ is supported at a single point, take $w_2=0$. By Theorem~\ref{th:blocks},
\[
\begin{aligned}
 \lambda(X_{p,2})^p&=\min_{\nu\in\PP_2}\max_\theta P_\nu(\theta),
 &\qquad \mu(X_{p,2})^p&=2 &&(1\le p\le2),\\
 \lambda(X_{p,2})^p&=2,
 &\mu(X_{p,2})^p&=\max_{\nu\in\PP_2}\min_\theta P_\nu(\theta)
 &&(2\le p<\infty).
\end{aligned}
\]
We first bound the maximum and minimum of $P_\nu$ for arbitrary $\nu$.
Choose $\theta$ so that $\RealPart(e^{\iu\theta}\bar z_j)\le0$ for both $j=1,2$.
If $z_1+z_2\ne0$, take $e^{\iu\theta}=-(z_1+z_2)/|z_1+z_2|$. Then
\[
 \RealPart(e^{\iu\theta}\bar z_j)
 =-\frac{1+\RealPart(z_1\bar z_2)}{|z_1+z_2|}\le0
 \qquad(j=1,2).
\]
If $z_1+z_2=0$, take $e^{\iu\theta}=\iu z_1$ so that both real parts vanish.
In either case,
\[
 |1-e^{\iu\theta}\bar z_j|^2=2-2\RealPart(e^{\iu\theta}\bar z_j)\ge2,
 \qquad
 P_\nu(\theta)=\sum_{j=1}^2w_j|1-e^{\iu\theta}\bar z_j|^p\ge2^{p/2}.
\]
Replacing $\theta$ by $\theta+\pi$ changes the sign of both real parts.
Thus $|1-e^{\iu(\theta+\pi)}\bar z_j|^2=2+2\RealPart(e^{\iu\theta}\bar z_j)\le2$,
so $P_\nu(\theta+\pi)\le2^{p/2}$. Hence every $\nu\in\PP_2$ satisfies
\[
 \max_\theta P_\nu(\theta)\ge2^{p/2},
 \qquad
 \min_\theta P_\nu(\theta)\le2^{p/2}.
\]

To see that these bounds are sharp in the respective ranges of $p$, take
$\nu_0=\tfrac12\delta_1+\tfrac12\delta_{-1}$.
Set $a(t)=|1-e^{\iu t}|^2$ and $b(t)=|1+e^{\iu t}|^2$. Then $a(t)+b(t)=4$ and
\[
 P_{\nu_0}(t)=\tfrac12\bigl(a(t)^{p/2}+b(t)^{p/2}\bigr).
\]
For $1\le p\le2$, Jensen's inequality for the concave function $u\mapsto u^{p/2}$ gives
$P_{\nu_0}(t)\le ((a(t)+b(t))/2)^{p/2}=2^{p/2}$.
For $p\ge2$, the same function is convex and the inequality is reversed.
Both bounds are attained at $t=\pi/2$, where $a(t)=b(t)=2$. Hence
\[
 \min_{\nu\in\PP_2}\max_\theta P_\nu(\theta)=2^{p/2}\quad(1\le p\le2),
 \qquad
 \max_{\nu\in\PP_2}\min_\theta P_\nu(\theta)=2^{p/2}\quad(2\le p<\infty).
\]
Taking $p$-th roots in the formulas from Theorem~\ref{th:blocks} now gives
$(\lambda,\mu)=(\sqrt2,2^{1/p})$ for $1\le p\le2$ and
$(\lambda,\mu)=(2^{1/p},\sqrt2)$ for $2\le p<\infty$.
At $p=2$, both formulas give $(\sqrt2,\sqrt2)$.\par
\endgroup
\end{proof}
\section{Sharp polarization bounds for \texorpdfstring{$k$-node}{k-node} rules}

For an integer $k\ge2$, put $B_k=\binom{2k}{k}$ and take the exponent in $P_\nu$ to be $2k$ throughout this section. For $k=2$, a regular $2$-gon means a pair of antipodal points. We also allow real signed measures of total mass one in the potential. Its circular mean is then still $B_k$. The expansion
\begin{equation}\label{eq:bin}
 |1-e^{\iu t}|^{2k}=\sum_{j=-k}^k c_j e^{\iu jt},
 \qquad c_j=(-1)^j\binom{2k}{k-j}
\end{equation}
follows by multiplying $(1-e^{\iu t})^k(1-e^{-\iu t})^k$. Write $\widehat\nu(j)=\int \bar z^j\,d\nu(z)$. The $j$-th Fourier coefficient of $P_\nu$ is $c_j\widehat\nu(j)$.

The coefficient estimate below applies twice in the polarization argument. One polynomial vanishes on the support of the measure. The other factors the potential above its minimum or below its maximum.

\begin{lemma}\label{lem:auto}
{For an integer $k\ge2$ and $v=(v_0,\dots,v_k)\in\C^{k+1}$ with $\sum_{i=0}^k|v_i|^2=1$, set}
\[
 r_j(v)=\sum_{i=0}^{k-j}v_{i+j}\bar v_i,\qquad
 A(v)=\sum_{j=1}^k\frac{|r_j(v)|^2}{\binom{2k}{k-j}} .
\]
Then $A(v)\le1/4$. Equality is equivalent to $|v_0|=|v_k|=1/\sqrt2$ and $v_i=0$ for $0<i<k$. If $k\ge3$, then
\begin{equation}\label{eq:interiormass}
 A(v)\le\tfrac14-\tfrac16\sum_{i=1}^{k-1}|v_i|^2 .
\end{equation}
\end{lemma}

\begin{proof}
\begingroup
Set $s_i=\binom{k}{i}$ for $0\le i\le k$. For each $1\le j\le k$,
symmetry of the binomial coefficients and Vandermonde's identity \cite[(5.27)]{GKP} give
\[
 \sum_{i=0}^{k-j}s_i s_{i+j}
 =\sum_{i=0}^{k-j}\binom{k}{i}\binom{k}{k-j-i}
 =\binom{2k}{k-j}.
\]
Applying the triangle inequality and then Cauchy--Schwarz, we obtain
\begin{align*}
 |r_j(v)|^2
 &\le \left(\sum_{i=0}^{k-j}|v_{i+j}|\,|v_i|\right)^2\\
 &= \left(\sum_{i=0}^{k-j}\sqrt{s_i s_{i+j}}\,
        \frac{|v_{i+j}|\,|v_i|}{\sqrt{s_i s_{i+j}}}\right)^2\\
 &\le \left(\sum_{i=0}^{k-j}s_i s_{i+j}\right)
      \left(\sum_{i=0}^{k-j}
        \frac{|v_i|^2|v_{i+j}|^2}{s_i s_{i+j}}\right).
\end{align*}
Dividing by $\binom{2k}{k-j}$ cancels the first factor. Summing over $j$ gives
\[
 A(v)\le\sum_{j=1}^{k}\sum_{i=0}^{k-j}
       \frac{|v_i|^2|v_{i+j}|^2}{s_i s_{i+j}}
 =\sum_{0\le i<\ell\le k}\frac{|v_i|^2|v_\ell|^2}{s_i s_\ell}.
\]
The change of index $\ell=i+j$ gives a bijection onto the pairs
$0\le i<\ell\le k$, with inverse given by $j=\ell-i$.

Let $u=\sum_{i=1}^{k-1}|v_i|^2$. The normalization gives $0\le u\le1$
and $|v_0|^2+|v_k|^2=1-u$. Split the sum according to which of the indices $0$ and $k$ occur.
\begin{align*}
 \sum_{0\le i<\ell\le k}\frac{|v_i|^2|v_\ell|^2}{s_i s_\ell}
 &=\frac{|v_0|^2|v_k|^2}{s_0s_k}
   +\sum_{\ell=1}^{k-1}\frac{|v_0|^2|v_\ell|^2}{s_0s_\ell}\\
 &\quad+\sum_{i=1}^{k-1}\frac{|v_i|^2|v_k|^2}{s_i s_k}
   +\sum_{1\le i<\ell\le k-1}\frac{|v_i|^2|v_\ell|^2}{s_i s_\ell}.
\end{align*}
Here $s_0=s_k=1$. Since $s_{i+1}/s_i=(k-i)/(i+1)$ and $s_i=s_{k-i}$,
the sequence is nondecreasing up to its middle and symmetric about it.
In particular, $s_i\ge s_1=k$ for $1\le i\le k-1$. For the pair $(0,k)$,
\[
 |v_0|^2|v_k|^2\le
 \left(\frac{|v_0|^2+|v_k|^2}{2}\right)^2
 =\frac{(1-u)^2}{4}.
\]
The terms with exactly one endpoint index sum to at most
$(|v_0|^2+|v_k|^2)u/k=(1-u)u/k$.
When both indices are interior, each denominator is at least $k^2$, and
\[
 \sum_{1\le i<\ell\le k-1}|v_i|^2|v_\ell|^2
 =\tfrac12\left[u^2-\sum_{i=1}^{k-1}|v_i|^4\right]\le \frac{u^2}{2}.
\]
Combining these estimates gives
\[
 A(v)\le R_k(u):=\frac{(1-u)^2}{4}+\frac{(1-u)u}{k}+\frac{u^2}{2k^2}.
\]
For fixed $u\in[0,1]$, the last two terms are nonincreasing in $k$.
At $k=2$ and $k=3$, the expansions are
\[
\begin{aligned}
 R_2(u)
 &=\tfrac14(1-2u+u^2)+\tfrac12(u-u^2)+\tfrac18u^2
   =\tfrac14-\tfrac18u^2,\\
 R_3(u)
 &=\tfrac14(1-2u+u^2)+\tfrac13(u-u^2)+\tfrac1{18}u^2
   =\tfrac14-\tfrac16u-\tfrac1{36}u^2.
\end{aligned}
\]
Thus $A(v)\le R_2(u)\le1/4$ for $k\ge2$.
For $k\ge3$, the stronger bound $A(v)\le R_3(u)\le1/4-u/6$ proves~\eqref{eq:interiormass}.

If $A(v)=1/4$, the formula for $R_2(u)$ forces $u=0$.
Thus $v_1=\cdots=v_{k-1}=0$ and $|v_0|^2+|v_k|^2=1$.
In this case, $r_j(v)=0$ for $1\le j<k$ and $r_k(v)=v_k\bar v_0$,
so $A(v)=|v_0|^2|v_k|^2$. Since $|v_0|^2+|v_k|^2=1$, the product is $1/4$
exactly when $|v_0|^2=|v_k|^2=1/2$. Conversely, if the interior coefficients are zero
and $|v_0|=|v_k|=1/\sqrt2$, then $A(v)=|v_0|^2|v_k|^2=1/4$.\par
\endgroup
\end{proof}

\begin{theorem}\label{th:diagonal}
Let $k\ge2$. Every real signed measure $\nu$ of total mass one supported on at most $k$ points of the unit circle satisfies
\begin{equation}\label{eq:twosides}
 \min_\theta P_\nu(\theta)\le B_k-2,
 \qquad \max_\theta P_\nu(\theta)\ge B_k+2 .
\end{equation}
Equality in either inequality holds exactly for equal masses at the vertices of a rotated regular $k$-gon. Such a measure gives equality in both.
\end{theorem}
\begin{proof}
\begingroup
Let $z_1,z_2,\dots,z_m$ be the distinct support points of $\nu$, where $m\le k$.
Form the polynomial $\prod_{s=1}^m(z-z_s)$, divide it by the Euclidean
norm of its coefficient vector, and pad the vector with zeros if $m<k$.
This gives $V(z)=\sum_{i=0}^k v_i z^i$ with $\sum_{i=0}^k|v_i|^2=1$.
Since $V(z_s)=0$ for $1\le s\le m$, $\int_{\T}|V|^2\,d\nu=0$ even when some weights are negative. On $\T$, the product
$V(z)\overline{V(z)}$ has constant coefficient $\sum_i|v_i|^2$ and coefficient
$r_j(v)=\sum_{i=0}^{k-j}v_{i+j}\bar v_i$ at $z^j$ for $1\le j\le k$. Thus
\[
\begin{aligned}
 |V(z)|^2
 &=\left(\sum_{i=0}^k v_i z^i\right)
   \left(\sum_{\ell=0}^k\bar v_\ell\bar z^\ell\right)\\
 &=1+\sum_{j=1}^k
   \bigl(r_j(v)z^j+\overline{r_j(v)}\,\bar z^j\bigr).
\end{aligned}
\]
Since $\nu$ is real, $\int z^j\,d\nu=\overline{\widehat\nu(j)}$.
Integrating the expansion and using $\nu(\T)=1$ yields
\begin{equation}\label{eq:annidentity}
 0=\int_{\T}|V|^2\,d\nu
  =1+2\RealPart\left(\sum_{j=1}^k r_j(v)\,\overline{\widehat\nu(j)}\right).
\end{equation}
The real part of the sum in \eqref{eq:annidentity} is $-1/2$.
Taking absolute values and then applying the triangle inequality gives
\begin{equation}\label{eq:ann}
 1\le 2\left|\sum_{j=1}^k r_j(v)\,\overline{\widehat\nu(j)}\right|
   \le 2\sum_{j=1}^k |r_j(v)|\,|\widehat\nu(j)|.
\end{equation}

By \eqref{eq:ann}, at least one of the moments $\widehat\nu(j)$ with $1\le j\le k$
is nonzero. By \eqref{eq:bin}, $c_j\ne0$ for this index. Thus the corresponding Fourier coefficient $c_j\widehat\nu(j)$ of $P_\nu$ is nonzero, and $P_\nu$ is nonconstant. Write $F=P_\nu-B_k$. This real
trigonometric polynomial has mean zero, and therefore $\min_\theta F(\theta)<0<\max_\theta F(\theta)$.
For the lower and upper extrema of $P_\nu$, respectively, use the following
choices of $\delta$ and $Q$:
\[
\begin{aligned}
 \delta&=-\min_\theta F(\theta), & Q(e^{\iu \theta})&=1+F(\theta)/\delta,\\
 \delta&=\max_\theta F(\theta),  & Q(e^{\iu \theta})&=1-F(\theta)/\delta .
\end{aligned}
\]
In both cases $\delta>0$ and $Q\ge0$ on the circle. Its degree is at most $k$
and its mean is $1$.

By the scalar Fej\'er--Riesz theorem \cite[Section~1]{FR}, $Q$ is the squared modulus
of a polynomial of degree at most $k$ on the unit circle. Averaging the
squared modulus leaves only its constant coefficient, giving
\[
 Q(e^{\iu \theta})=\left|\sum_{\ell=0}^k a_\ell e^{\iu \ell\theta}\right|^2,
 \qquad \sum_{\ell=0}^k|a_\ell|^2=\frac{1}{2\pi}\int_0^{2\pi}Q(e^{\iu\theta})\,d\theta=1.
\]
For $1\le j\le k$, the coefficient of $e^{\iu  j\theta}$ in this expansion
is $r_j(a)$. Since $F$ has coefficient $c_j\widehat\nu(j)$ at that frequency,
comparing coefficients gives $r_j(a)=\pm c_j\widehat\nu(j)/\delta$, with the plus sign for $\delta=-\min_\theta F(\theta)$ and the minus sign for $\delta=\max_\theta F(\theta)$. Thus
\begin{equation}\label{eq:factormom}
 |\widehat\nu(j)|=\delta\,\frac{|r_j(a)|}{|c_j|}
 \qquad (1\le j\le k).
\end{equation}
Substitute \eqref{eq:factormom} into \eqref{eq:ann} and use
$|c_j|=\binom{2k}{k-j}$. Cauchy--Schwarz gives
\begin{align*}
 1 &\le 2\delta\sum_{j=1}^k\frac{|r_j(v)|\,|r_j(a)|}{\binom{2k}{k-j}}\\
   &\le 2\delta
      \left(\sum_{j=1}^k\frac{|r_j(v)|^2}{\binom{2k}{k-j}}\right)^{1/2}
      \left(\sum_{j=1}^k\frac{|r_j(a)|^2}{\binom{2k}{k-j}}\right)^{1/2}.
\end{align*}
Both coefficient vectors are normalized, so Lemma~\ref{lem:auto} gives
$A(v),A(a)\le1/4$. The preceding inequalities therefore yield
\begin{equation}\label{eq:certificate}
 1\le 2\delta\sqrt{A(v)A(a)}\le \delta/2 .
\end{equation}
Thus $\delta\ge2$. In the first case this reads $B_k-\min_\theta P_\nu(\theta)\ge2$.
In the second it reads $\max_\theta P_\nu(\theta)-B_k\ge2$, giving \eqref{eq:twosides}.

Suppose equality holds in either bound of \eqref{eq:twosides}.
For that choice, $\delta=2$, so \eqref{eq:certificate} gives
$1\le4\sqrt{A(v)A(a)}\le1$. Since $A(v),A(a)\le1/4$, both must equal $1/4$.
The Cauchy--Schwarz step also attains equality, so the nonnegative vectors
$\bigl(|r_j(v)|/\sqrt{|c_j|}\bigr)_{j=1}^k$ and
$\bigl(|r_j(a)|/\sqrt{|c_j|}\bigr)_{j=1}^k$ are proportional.

By Lemma~\ref{lem:auto}, $V(z)=v_0+v_k z^k$ with
$|v_0|=|v_k|=1/\sqrt2$. Choose $\xi\in\T$ with $\xi^k=-v_0/v_k$ and put
$\omega=e^{2\pi \iu /k}$. The zeros of $V$ are the vertices
$\xi\omega^\ell$, $0\le\ell<k$, so every support point of $\nu$ is among
those vertices. Applying the lemma to $a$ gives $a_1=\cdots=a_{k-1}=0$.
In the sum defining $r_j(a)$ with $1\le j<k$, each product contains an
interior coefficient, so $r_j(a)=0$. Equation~\eqref{eq:factormom} then
gives $\widehat\nu(j)=0$ for $1\le j<k$.

Let $t_\ell$ be the mass of $\nu$ at $\xi\omega^\ell$, allowing zero if the
vertex is outside the support. For $0\le j<k$,
\[
 \sum_{\ell=0}^{k-1}t_\ell\omega^{-\ell j}=\xi^j\widehat\nu(j).
\]
The right side equals $1$ at $j=0$ and vanishes for $1\le j<k$.
Using $\sum_{j=0}^{k-1}\omega^{j(\ell-r)}=k$ for $\ell=r$ and $0$ otherwise, we obtain
\[
 t_\ell=\frac1k\sum_{j=0}^{k-1}\xi^j\widehat\nu(j)\omega^{\ell j}
       =\frac1k\qquad(0\le\ell<k).
\]

Conversely, for the equally weighted measure at these vertices, write
$\xi=e^{\iu \theta_0}$. Among the frequencies $-k,\dots,k$, only $0,\pm k$ survive integration of the translated kernel in \eqref{eq:bin} against $\nu$. Here $\widehat\nu(\pm k)=e^{\mp \iu  k\theta_0}$
and $c_k=c_{-k}=(-1)^k$. Hence
\[
 P_\nu(\theta)=B_k+2(-1)^k\cos\bigl(k(\theta-\theta_0)\bigr).
\]
At $\theta=\theta_0$ and $\theta=\theta_0+\pi/k$, the cosine takes the values
$1$ and $-1$. Thus the minimum is $B_k-2$ and the maximum is $B_k+2$.\par
\endgroup
\end{proof}

\begin{corollary}\label{cor:sharpblock}
For $k\ge2$ and $k$ nonzero complex Hilbert summands,
\[
 \lambda(X_{2k,k})=2^{1/(2k)},\qquad
 \mu(X_{2k,k})=\left[\binom{2k}{k}-2\right]^{1/(2k)} .
\]
If $2\le n<k$, then $\mu(X_{2k,n})^{2k}<B_k-2$.
For $k\ge3$, a unit pair $(x,y)$ attains $\mu(X_{2k,k})$ exactly when
\[
 \|x_j\|= k^{-1/(2k)},\qquad y_j=\eta_j x_j \quad(1\le j\le k)
\]
and the $\eta_j$ are, in some order, the vertices of a rotated regular $k$-gon.
\end{corollary}
\begin{proof}
\begingroup
Theorem~\ref{th:blocks}, applied with $p=2k$ and $n=k$, gives
\[
 \lambda(X_{2k,k})^{2k}=2,
 \qquad
 \mu(X_{2k,k})^{2k}=\max_{\nu\in\PP_k}\min_\theta P_\nu(\theta).
\]
By Theorem~\ref{th:diagonal}, the maximum is at most $B_k-2$, and the
uniform measure on the vertices of a regular $k$-gon attains it. Taking $2k$-th roots now gives the stated values of
$\lambda(X_{2k,k})$ and $\mu(X_{2k,k})$.

For $2\le n<k$, Theorem~\ref{th:blocks} identifies $\mu(X_{2k,n})^{2k}$
with the maximum of $\min_\theta P_\nu(\theta)$ over $\PP_n$ and ensures that
the maximum is attained. Since $\PP_n\subset\PP_k$, it is at most $B_k-2$.
Equality would require a maximizing measure to have $k$ support points by
Theorem~\ref{th:diagonal}, whereas a measure in $\PP_n$ has at most $n$.
Hence $\mu(X_{2k,n})^{2k}<B_k-2$.

Suppose $k\ge3$ and let $x=(x_j)$ and $y=(y_j)$ be unit vectors in $X_{2k,k}$.
Use the notation of Theorem~\ref{th:blocks}, with
\[
 a_j=\|x_j\|,\qquad b_j=\|y_j\|,\qquad
 w_j=\tfrac12(a_j^{2k}+b_j^{2k}),\qquad \sum_{j=1}^k w_j=1.
\]
For $w_j>0$, define $h_j=2|\langle x_j,y_j\rangle|/(a_j^2+b_j^2)$.
These numbers lie in $[0,1]$, and $h=\sum_{w_j>0} w_jh_j$ also lies in $[0,1]$.
For $h>0$, let $\nu$ be the associated probability measure from that theorem.
The phase estimate in its proof and Theorem~\ref{th:diagonal} give
\[
\begin{aligned}
 \min_\theta\|x+e^{\iu \theta}y\|^{2k}
 &\le (1-h)2^k+h\min_\theta P_\nu(\theta)\\
 &\le (1-h)2^k+h(B_k-2).
\end{aligned}
\]
For $h=0$, the phase estimate gives the upper bound $2^k$.
For $k\ge3$, Vandermonde's identity gives
$B_k-2^k=\sum_{j=0}^k\binom{k}{j}\bigl(\binom{k}{j}-1\bigr)\ge2k(k-1)>2$,
using the terms $j=1,k-1$. Thus $2^k<B_k-2$.
If $(x,y)$ attains $\mu(X_{2k,k})$, its phase minimum satisfies
\[
 \min_\theta\|x+e^{\iu\theta}y\|^{2k}=\mu(X_{2k,k})^{2k}=B_k-2,
\]
where the last equality was proved above. Since $2^k<B_k-2$, we have $h>0$.
If $h<1$, substituting this phase minimum into the estimate gives
\[
 B_k-2\le(1-h)2^k+h\min_\theta P_\nu(\theta)<B_k-2,
\]
a contradiction. Hence $h=1$. Since $h=\sum_{w_j>0}w_jh_j$ and $h_j\le1$,
we have $h_j=1$ whenever $w_j>0$.

For those indices, $2|\langle x_j,y_j\rangle|=a_j^2+b_j^2$.
Equality throughout
$2|\langle x_j,y_j\rangle|\le2a_jb_j\le a_j^2+b_j^2$
gives $a_j=b_j$ and $y_j=\eta_j x_j$ with $|\eta_j|=1$.
Then $w_j=a_j^{2k}$ and $\sum_j a_j^{2k}=1$.
With the phase convention of Theorem~\ref{th:blocks}, $q_j=\langle x_j,y_j\rangle=\bar\eta_j a_j^2$, so $e^{\iu\psi_j}=-q_j/|q_j|=-\bar\eta_j$. Thus
\[
 \nu=\sum_{w_j>0}w_jh_j\,\delta_{e^{\iu\psi_j}}
    =\sum_{w_j>0}a_j^{2k}\,\delta_{-\bar\eta_j}.
\]
Indeed, $y_j=\eta_j x_j$ gives
\[
 \|x+e^{\iu\theta}y\|^{2k}
 =\sum_{w_j>0}a_j^{2k}|1+e^{\iu\theta}\eta_j|^{2k}
 =P_\nu(\theta).
\]
Hence $\min_\theta P_\nu(\theta)=B_k-2$. By the equality case of
Theorem~\ref{th:diagonal}, $\nu$ has mass $1/k$ at every vertex of a regular $k$-gon.
There are exactly $k$ summands, so each contributes a distinct vertex and
$\|x_j\|=a_j=k^{-1/(2k)}$ for every $j$. The map $z\mapsto-\bar z$ sends
the vertices of a regular $k$-gon to those of a rotated regular $k$-gon.
Thus the $\eta_j$ also form such a vertex set.

Conversely, suppose $\|x_j\|=k^{-1/(2k)}$, $y_j=\eta_j x_j$, and the $\eta_j$
are the vertices of a rotated regular $k$-gon. Then $\nu$ in the identity
above is uniform on the vertices of a regular $k$-gon. By
Theorem~\ref{th:diagonal}, $\min_\theta P_\nu(\theta)=B_k-2$, so
$\min_\theta\|x+e^{\iu\theta}y\|^{2k}=B_k-2$ and $(x,y)$ attains $\mu(X_{2k,k})$.\par
\endgroup
\end{proof}
\begin{proposition}\label{prop:even}
If $p=2k$, $k\ge2$, then $\mu(X_{2k,n})^{2k}\le\binom{2k}{k}$, with equality exactly when $n\ge k+1$. At the threshold $n=k+1$, the unique extremal measure in \eqref{eq:high}, up to a common rotation, is the uniform measure on the $(k+1)$st roots of unity.
\end{proposition}
\begin{proof}
\begingroup
Apply \eqref{eq:high} of Theorem~\ref{th:blocks} with $p=2k$, and put
$B_k=\binom{2k}{k}$. For $\nu\in\PP_n$, the potential is
\[
 P_\nu(\theta)=\int_{\T}|1-e^{\iu\theta}\bar z|^{2k}\,d\nu(z).
\]
By the kernel expansion \eqref{eq:bin}, its mean with respect to normalized
Haar measure is
\[
 \int_{\T}P_\nu(\theta)\,dm(\theta)=B_k.
\]
For every $\theta$ we have $\min_t P_\nu(t)\le P_\nu(\theta)$.
Integrating over the phase gives
\[
 \min_\theta P_\nu(\theta)
 \le \int_{\T}P_\nu(\theta)\,dm(\theta)=B_k .
\]
Taking the maximum over $\nu\in\PP_n$ and using \eqref{eq:high}, we obtain
\[
 \mu(X_{2k,n})^{2k}
 =\max_{\nu\in\PP_n}\min_\theta P_\nu(\theta)
 \le B_k=\binom{2k}{k}.
\]

We now examine equality. By continuity,
$\min_\theta P_\nu(\theta)=B_k$ if and only if $P_\nu(\theta)\equiv B_k$.
Indeed, if the minimum is $B_k$, then $P_\nu-B_k$ is nonnegative with
mean zero, so it vanishes everywhere. Substituting the kernel expansion
\[
 |1-e^{\iu t}|^{2k}=\sum_{j=-k}^k c_j e^{\iu jt},
 \qquad c_j=(-1)^j\binom{2k}{k-j}
\]
into the potential gives
\[
 P_\nu(\theta)=\sum_{j=-k}^k c_j\widehat\nu(j)e^{\iu j\theta},
 \qquad \widehat\nu(j)=\int_{\T}\bar z^j\,d\nu(z).
\]
Here $\widehat\nu(0)=1$. Since $c_j\ne0$ for $1\le |j|\le k$ and the
negative-frequency moments are conjugates of the positive-frequency ones,
$P_\nu(\theta)\equiv B_k$ exactly when $\widehat\nu(j)=0$ for $1\le j\le k$.

In that case the monomials $1,z,z^2,\ldots,z^k$ are orthonormal in $L^2(\nu)$:
for $0\le i,j\le k$, their inner product $\langle z^i,z^j\rangle=\widehat\nu(j-i)$
is one if $i=j$ and zero otherwise. Thus $L^2(\nu)$ has dimension at least
$k+1$, so the support of $\nu$ has at least $k+1$ points.

If $n<k+1$, no measure in $\PP_n$ satisfies the moment conditions. Thus
$\min_\theta P_\nu(\theta)<B_k$ for every $\nu\in\PP_n$. The maximum
in \eqref{eq:high} is attained, giving $\mu(X_{2k,n})^{2k}<B_k$.

If $n\ge k+1$, take the uniform probability measure on the $(k+1)$st
roots of unity,
\[
 \nu=\frac1{k+1}\sum_{\ell=0}^k\delta_{w^\ell},
 \qquad w=e^{2\pi \iu/(k+1)} .
\]
For $1\le j\le k$, the geometric sum gives
\[
 \widehat\nu(j)
 =\frac1{k+1}\sum_{\ell=0}^k(w^\ell)^{-j}=0 .
\]
Thus $P_\nu(\theta)\equiv B_k$, and the upper bound is attained.

Finally, let $n=k+1$ and suppose that $\nu=\sum_{\ell=0}^k w_\ell\delta_{z_\ell}$
attains $B_k$ in \eqref{eq:high}. Then $\widehat\nu(j)=0$ for $1\le j\le k$.
As shown above, this forces $k+1$ distinct support points with $w_\ell>0$. The orthonormality of the monomials gives $M^*M=I$
for the square matrix $M=(\sqrt{w_\ell}z_\ell^j)_{0\le\ell,j\le k}$, so
$MM^*=I$ as well. Row $\ell$ has squared norm $(k+1)w_\ell=1$, so all
weights are equal. Dividing $(MM^*)_{\ell i}=0$ by $\sqrt{w_\ell w_i}$ gives
\[
 \sum_{j=0}^k (z_\ell\bar z_i)^j=0\qquad(i\ne \ell).
\]
Fix $i$. For $\ell\ne i$, the ratio $z_\ell\bar z_i$ differs from $1$.
The geometric sum gives $(z_\ell\bar z_i)^{k+1}=1$. The $k$ distinct ratios
exhaust the nontrivial $(k+1)$st roots of unity, so $\nu$ is uniform on
$\{z_iw^\ell:0\le\ell\le k\}$.\par
\endgroup
\end{proof}

Table~\ref{tab:even} lists the values of $\mu^{2k}$ given by Corollaries~\ref{cor:planes} and~\ref{cor:sharpblock} and Proposition~\ref{prop:even}. They apply to scalar coordinates and to arbitrary nonzero complex Hilbert summands.
\begin{table}[htbp]
\caption{Exact values of $\mu(X_{2k,n})^{2k}$ for selected exponents and numbers of summands.}\label{tab:even}
\centering
\begin{tabular}{@{}cccc@{}}
\toprule
Exponent $2k$ & Two summands & $k$ summands & $k+1$ or more summands\\
\midrule
$4$ & $4$ & $4$ & $6$\\
$6$ & $8$ & $18$ & $20$\\
$8$ & $16$ & $68$ & $70$\\
$10$ & $32$ & $250$ & $252$\\
\bottomrule
\end{tabular}
\end{table}
\section{Stability and optimal sampling}

In this section, $k\ge2$ is an integer and $P_\nu$ denotes the potential with exponent $p=2k$. We ask how close a probability measure supported on at most $k$ points must be to a regular configuration if its potential nearly attains either bound in Theorem~\ref{th:diagonal}. The estimate below concerns each node and each weight individually. Distances between points in the statement are chordal distances.

\begin{theorem}\label{th:stability}
Fix an integer $k\ge3$ and set $p=2k$. There are constants $C_k,\varepsilon_k>0$ with the following property. Let $\nu\in\PP_k$, and suppose that at least one of $B_k-\min P_\nu$ and $\max P_\nu-B_k$ is at most $2+\varepsilon$, where $0\le\varepsilon\le\varepsilon_k$. Then $\nu$ has exactly $k$ atoms. There exist $\xi\in\T$ and a numbering $z_0,\ldots,z_{k-1}$ of the atoms, with respective masses $w_j$, such that
\[
 \max_{0\le j<k}\left(|z_j-\xi e^{2\pi \iu  j/k}|+|w_j-1/k|\right)
 \le C_k\sqrt{\varepsilon}.
\]
\end{theorem}
\begin{proof}
\begingroup
Choose a side on which the hypothesis holds. Set
$\delta=B_k-\min_\theta P_\nu(\theta)$ for the lower side and
$\delta=\max_\theta P_\nu(\theta)-B_k$ for the upper side. By
Theorem~\ref{th:diagonal}, $2\le\delta\le2+\varepsilon$.
Use the spectral factor coefficients $a$ and the polynomial
$V(z)=\sum_{i=0}^k v_i z^i$ from that proof. Equation~\eqref{eq:certificate}
gives $A(a)A(v)\ge1/(4\delta^2)$. Each factor is at most $1/4$ by
Lemma~\ref{lem:auto}, so
\[
 A(a),A(v)\ge\delta^{-2}\ge(2+\varepsilon)^{-2}.
\]
Applying \eqref{eq:interiormass} to $v$ gives
\[
 \sum_{i=1}^{k-1}|v_i|^2
 \le6\bigl(\tfrac14-A(v)\bigr)
 \le6\bigl(\tfrac14-(2+\varepsilon)^{-2}\bigr)
 =O_k(\varepsilon).
\]
The same estimate for $a$ gives $\sum_{i=1}^{k-1}|a_i|^2=O_k(\varepsilon)$.
In what follows, $C_k$ depends only on $k$ and may change from one estimate
to the next.

We claim that $|v_k|\ge1/3$ for sufficiently small $\varepsilon$.
Otherwise there are $\varepsilon_m\to0$ and normalized coefficient
vectors $v^{(m)}$ with $|v_k^{(m)}|<1/3$. Since
$(2+\varepsilon_m)^{-2}\le A(v^{(m)})\le1/4$, we have $A(v^{(m)})\to1/4$.
The unit sphere of $\C^{k+1}$ is compact, so a subsequence converges to
a unit vector $v^*$. Continuity gives $A(v^*)=1/4$ and $|v_k^*|\le1/3$,
whereas equality in Lemma~\ref{lem:auto} gives
$|v_0^*|=|v_k^*|=1/\sqrt2>1/3$. This proves the claim. In particular, the support has exactly $k$ points, since the construction of $V$ gives $v_k=0$ whenever the support has fewer than $k$ points.

Fix a support point $\xi$. At any support point $z$, subtract
$V(\xi)=0$ from $V(z)=0$ to obtain
\[
 V(z)-V(\xi)=v_k(z^k-\xi^k)+\sum_{i=1}^{k-1}v_i(z^i-\xi^i)=0.
\]
By Cauchy--Schwarz,
\[
 \left|\sum_{i=1}^{k-1}v_i(z^i-\xi^i)\right|
 \le\left(\sum_{i=1}^{k-1}|v_i|^2\right)^{1/2}
      \left(\sum_{i=1}^{k-1}|z^i-\xi^i|^2\right)^{1/2}
 \le C_k\sqrt{\varepsilon}.
\]
The last bound uses $|z^i-\xi^i|\le2$ and
$\sum_{i=1}^{k-1}|v_i|^2=O_k(\varepsilon)$. Dividing by $|v_k|\ge1/3$
now gives $|z^k-\xi^k|\le C_k\sqrt{\varepsilon}$.

Let $w=e^{2\pi \iu/k}$. The estimate above shows that each support point $z$
is within chordal distance $O_k(\sqrt{\varepsilon})$ of the rotated set of
$k$th roots $\left\{\xi w^j:0\le j<k\right\}$.
For each $z$ on the circle, choose a nearest vertex $\Pi(z)$, breaking ties by the smallest index. For $z$ in the support, write
$z=\Pi(z)e^{\iu t}$ with $|t|\le\pi/k$.
Since $\Pi(z)^k=\xi^k$, the chord lengths satisfy
\[
 |z^k-\xi^k|=2|\sin(kt/2)|\ge\frac{2k}{\pi}|t|,
 \qquad |z-\Pi(z)|=2|\sin(t/2)|\le |t|.
\]
Thus the displacement $|z-\Pi(z)|$ of each support point is at most
$C_k\sqrt{\varepsilon}$. The projected measure is
$\widetilde\nu=\Pi_\#\nu$, with vertex masses
\[
 b_\ell=\nu\bigl(\Pi^{-1}(\{\xi w^\ell\})\bigr),
 \qquad \ell=0,1,\ldots,k-1.
\]
In particular, $b_\ell\ge0$, $\sum_{\ell=0}^{k-1}b_\ell=1$, and
$\widehat{\widetilde\nu}(0)=1$.

For $1\le j<k$, write $r_j(a)=\sum_{i=0}^{k-j}a_{i+j}\bar a_i$.
Separate the term with $i=0$ and apply Cauchy--Schwarz to the remaining terms:
\[
\begin{aligned}
 |r_j(a)|
 &\le |a_j|\,|a_0|
   +\left(\sum_{i=1}^{k-j}|a_{i+j}|^2\right)^{1/2}
    \left(\sum_{i=1}^{k-j}|a_i|^2\right)^{1/2}\\
 &\le 2\left(\sum_{i=1}^{k-1}|a_i|^2\right)^{1/2}
 \le C_k\sqrt{\varepsilon}.
\end{aligned}
\]
Here we used $\sum_{i=0}^k|a_i|^2=1$ and $1\le j<k$.
Equation~\eqref{eq:factormom} in the proof of Theorem~\ref{th:diagonal} gives
\[
 |\widehat\nu(j)|=\delta\,\frac{|r_j(a)|}{|c_j|}
 \le C_k\sqrt{\varepsilon},
 \qquad 1\le j<k.
\]
The bound uses $\delta\le2+\varepsilon$ and the fact that $c_j$ is nonzero
and depends only on $k,j$. Since $|z^j-\Pi(z)^j|\le j|z-\Pi(z)|$,
the definition of the pushforward and $\nu(\T)=1$ give
\[
\begin{aligned}
 |\widehat{\widetilde\nu}(j)-\widehat\nu(j)|
 &=\left|\int_{\T}
    \bigl(\overline{\Pi(z)}^{\,j}-\bar z^j\bigr)\,d\nu(z)\right|\\
 &\le j\int_{\T}|z-\Pi(z)|\,d\nu(z)
 \le C_k\sqrt{\varepsilon},\qquad 1\le j<k.
\end{aligned}
\]
Combining these bounds yields $|\widehat{\widetilde\nu}(j)|\le C'_k\sqrt{\varepsilon}$
for $1\le j<k$.

Since $\widetilde\nu$ is supported on $\{\xi w^\ell:0\le\ell<k\}$,
for $0\le j<k$ we have
\[
 \xi^j\widehat{\widetilde\nu}(j)=\sum_{r=0}^{k-1}b_r w^{-jr}.
\]
Multiply by $w^{j\ell}$ and sum over $j=0,\ldots,k-1$.
By discrete Fourier orthogonality \cite[(3.11.37)]{DLMFDFT}, $\sum_{j=0}^{k-1}w^{j(\ell-r)}=k\mathbf1_{\ell=r}$, so
\[
 \sum_{j=0}^{k-1}\xi^j w^{j\ell}\widehat{\widetilde\nu}(j)
 =\sum_{r=0}^{k-1}b_r\sum_{j=0}^{k-1}w^{j(\ell-r)}
 =k b_\ell .
\]
The term with $j=0$ is $1$. Subtracting it and dividing by $k$ gives
the identity below, and the moment bounds give the estimate:
\begin{equation}\label{eq:vertexmasses}
\begin{aligned}
 b_\ell-\frac1k
 &=\frac1k\sum_{j=1}^{k-1}\xi^j w^{j\ell}\widehat{\widetilde\nu}(j),\\
 \left|b_\ell-\frac1k\right|
 &\le\frac{k-1}{k}C'_k\sqrt{\varepsilon},
 \qquad 0\le\ell<k .
\end{aligned}
\end{equation}
Choose $\varepsilon_k$ small enough that the upper bound is at most
$1/(2k)$. Then $b_\ell>0$ at every vertex. Each of the $k$ vertices
therefore receives at least one atom, and $\nu$ has at most $k$ atoms.
It follows that exactly one atom $z_\ell$ projects to each vertex
$\xi w^\ell$. Its original weight $w_\ell$ is the projected mass $b_\ell$.
The displacement bound together with \eqref{eq:vertexmasses} gives the
stated estimate.\par
\endgroup
\end{proof}

Let $E_p$ be the two-dimensional subspace $\{a+bz:a,b\in\C\}$ of $L^p(\T,m)$, where $m$ is normalized Haar measure. We use the unique continuous representative of each element of $E_p$. A positive sampling rule $\nu$ assigns to $f$ the discrete seminorm $(\int|f|^p\,d\nu)^{1/p}$. Define its distortion as the ratio of the maximum to the minimum of this seminorm on the unit sphere of $E_p$, with value $+\infty$ if the minimum is zero. This ratio is unchanged under common scaling of the weights, so we may take $\nu$ to be a probability measure.

\begin{theorem}\label{th:sampling}
For $k\ge2$ the smallest distortion of a positive sampling rule on $E_{2k}$ using at most $k$ nodes is
\[
 \left(\frac{B_k+2}{B_k-2}\right)^{1/(2k)} .
\]
The minimizing rules are exactly those with equal positive weights on the vertices of a regular $k$-gon, up to rotation. With the weights normalized to sum to one, the minimum and maximum of the ratio of the discrete integral of $|f|^{2k}$ to its Haar integral, as $f$ ranges over nonzero elements of $E_{2k}$, are $1-2/B_k$ and $1+2/B_k$.
\end{theorem}
\begin{proof}
\begingroup
Normalize the weights so that $\nu\in\PP_k$. For $t\in\mathbb R$, take $f_t(z)=1-e^{-\iu t}z\in E_{2k}$.
On the unit circle, $1-e^{-\iu  t}z$ and $1-e^{\iu  t}\bar z$ are conjugates, so
\[
 \int_{\T}|f_t|^{2k}\,dm=B_k,\qquad
 \int_{\T}|f_t|^{2k}\,d\nu=P_\nu(t).
\]
The first identity is the circle mean of the kernel. By Theorem~\ref{th:diagonal},
$\min_t P_\nu(t)\le B_k-2$ and $\max_t P_\nu(t)\ge B_k+2$.
Choose phases $t_1,t_2$ at the minimum and maximum, respectively. Then
\[
 \frac{P_\nu(t_1)}{B_k}\le1-\frac2{B_k},
 \qquad
 \frac{P_\nu(t_2)}{B_k}\ge1+\frac2{B_k}.
\]

Now let $\nu_*$ be the uniform measure on a regular $k$-gon. A rotation
changes only the phase of $b$ in $a+bz$ and preserves its Haar norm,
so we may take the nodes to be the $k$th roots of unity.
For $f(z)=a+bz\in E_{2k}$ the binomial expansion gives
\[
 (a+bz)^k=\sum_{j=0}^k\binom{k}{j}a^{k-j}b^j z^j .
\]
Multiplying by its conjugate on the circle yields
\[
 |a+bz|^{2k}
 =\sum_{j=0}^k\sum_{\ell=0}^k
   \binom{k}{j}\binom{k}{\ell}
   a^{k-j}\bar a^{\,k-\ell}b^j\bar b^{\,\ell}z^{j-\ell}.
\]
Integration against $m$ retains just the terms with $j=\ell$, giving
\[
 \int_{\T}|a+bz|^{2k}\,dm
 =M(a,b):=\sum_{j=0}^k\binom{k}{j}^2|a|^{2(k-j)}|b|^{2j}.
\]
Integrating against $\nu_*$ gives
\[
\begin{aligned}
 \int_{\T}|a+bz|^{2k}\,d\nu_*
 &=\sum_{j=0}^k\sum_{\ell=0}^k
   \binom{k}{j}\binom{k}{\ell}a^{k-j}\bar a^{\,k-\ell}b^j\bar b^{\,\ell}\\
 &\qquad{}\times \left(\frac1k\sum_{z^k=1}z^{j-\ell}\right).
\end{aligned}
\]
For every integer $s$, we use the discrete orthogonality relation {\cite[Section~3, following (3.8)]{TW}}
\[
 \frac1k\sum_{z^k=1}z^s=
 \begin{cases}
  1,& k\mid s,\\
  0,& k\nmid s .
 \end{cases}
\]
Since $-k\le j-\ell\le k$, the surviving terms have $j=\ell$ or
$j-\ell=\pm k$. The terms with $(j,\ell)=(k,0)$ and $(0,k)$ are conjugates.
Hence
\[
 \int_{\T}|a+bz|^{2k}\,d\nu_*
 =M(a,b)+2\RealPart\bigl((\bar a b)^k\bigr).
\]
To bound the added term relative to $M(a,b)$, pair indices $j$ and
$k-j$ in the sum for $M(a,b)$. The arithmetic--geometric mean inequality gives
\[
\begin{aligned}
 M(a,b)
 &=\frac12\sum_{j=0}^k\binom{k}{j}^2
 \left(|a|^{2(k-j)}|b|^{2j}+|a|^{2j}|b|^{2(k-j)}\right)\\
 &\ge |ab|^k\sum_{j=0}^k\binom{k}{j}^2=B_k|ab|^k .
\end{aligned}
\]
The last equality is Vandermonde's identity. For $f\ne0$ we have
$M(a,b)>0$, and $-|ab|^k\le \RealPart((\bar a b)^k)\le |ab|^k$. Thus
\[
 M(a,b)-2|ab|^k
 \le\int_{\T}|a+bz|^{2k}\,d\nu_*
 \le M(a,b)+2|ab|^k .
\]
Dividing by $M(a,b)$ and using $M(a,b)\ge B_k|ab|^k$ gives
\[
 1-\frac2{B_k}
 \le\frac{\int_{\T}|f|^{2k}\,d\nu_*}{\int_{\T}|f|^{2k}\,dm}
 \le1+\frac2{B_k}.
\]
In the equality case of Theorem~\ref{th:diagonal}, the regular $k$-gon
with starting phase $\theta_0$ has potential
$P_{\nu_*}(t)=B_k+2(-1)^k\cos(k(t-\theta_0))$. For the test functions $f_t$,
the ratios $P_{\nu_*}(t)/B_k$ therefore fill the interval and attain
both endpoints. The distortion of this rule to the power $2k$ is
$(B_k+2)/(B_k-2)$.

Finally, let $\nu\in\PP_k$ have finite distortion. Write $U$
and $L$ for the maximum and minimum of the $2k$th power of its
discrete-to-continuous norm ratio. The test functions give
\[
 U\ge1+\frac2{B_k},\qquad 0<L\le1-\frac2{B_k}.
\]
The distortion to the power $2k$ is $U/L$, which is strictly greater
than $(B_k+2)/(B_k-2)$ if either inequality is strict. If both are
equalities, then $L\le \min_t P_\nu(t)/B_k$ and $\max_t P_\nu(t)/B_k\le U$,
so Theorem~\ref{th:diagonal} gives $\min_t P_\nu(t)=B_k-2$ and
$\max_t P_\nu(t)=B_k+2$. Its equality characterization shows that $\nu$
is uniform on the vertices of a regular $k$-gon.\par
\endgroup
\end{proof}

\begingroup
Now let $\nu$ be a quadrature rule with at most $k$ nodes and real
weights of total mass one. Write its worst relative integration error as
\[
 \mathcal E(\nu)=\sup_{0\ne f\in E_{2k}}
 \left|\frac{\int |f|^{2k}\,d\nu}{\int |f|^{2k}\,dm}-1\right|.
\]
For the same test functions $f_t$, we have $\int |f_t|^{2k}\,dm=B_k$
and $\int |f_t|^{2k}\,d\nu=P_\nu(t)$. Theorem~\ref{th:diagonal} applies to
real signed measures and gives
\[
 \mathcal E(\nu)\ge
 \max\left\{\frac{B_k-\min_t P_\nu(t)}{B_k},
            \frac{\max_t P_\nu(t)-B_k}{B_k}\right\}
 \ge\frac2{B_k}.
\]
For the uniform measure $\nu_*=\frac1k\sum_{j=0}^{k-1}\delta_{e^{2\pi \iu j/k}}$, the preceding
binomial calculation bounds the ratio for every $0\ne f\in E_{2k}$,
and the test functions attain both endpoints. Thus $\mathcal E(\nu_*)=2/B_k$.
If $\mathcal E(\nu)=2/B_k$, both one-sided errors in the display equal
$2/B_k$, so $\min_t P_\nu(t)=B_k-2$ and $\max_t P_\nu(t)=B_k+2$.
Theorem~\ref{th:diagonal} then makes $\nu$ the uniform measure on the
vertices of a rotated regular $k$-gon.\par
\endgroup

At $k=3$ the optimal sampling distortion on $E_6$ is $(11/9)^{1/6}$, {and the optimal real-weight rule has worst relative integration error $1/10$.} With $k+1$ nodes the regular rule is exact on $|a+bz|^{2k}$, since all nonconstant frequencies have order at most $k$. This exactness is the periodic trapezoidal rule for a trigonometric polynomial \cite[Corollary~3.3]{TW}. For the broader setting of unit-circle quadrature, see \cite{JNT}. Theorem~\ref{th:sampling} determines the exact cost of using one fewer sample. It optimizes over positive sampling rules on $E_{2k}$.
\section{Phase distributions for exponents other than even integers}

For $1\le p<\infty$ with $p\ne2$, define the gap between the Jarosz constant that depends on $n$ and its limiting value by
\[
 \Delta_{p,n}=
 \begin{cases}
  \lambda(X_{p,n})-b_p,&1\le p<2,\\
  b_p-\mu(X_{p,n}),&2<p<\infty .
 \end{cases}
\]
This gap is nonnegative by Theorem~\ref{th:blocks}, since the potential of every probability measure has mean $b_p^p$. Its value depends only on $n$ and $p$. We first establish an estimate for individual measures, including those with unequal weights and nearly coincident support points.

For nonnegative quantities $A$ and $B$, we write $A\asymp_p B$ when each is bounded by a positive constant times the other, with constants depending only on $p$. The notation $A\asymp B$ uses absolute constants.

\begin{lemma}\label{lem:fourier}
For $1\le p<\infty$, define the Fourier coefficients of $k_p(t)=|1-e^{\iu t}|^p$ by
\[
 c_j=\frac{1}{2\pi}\int_{-\pi}^{\pi}k_p(t)e^{-\iu jt}\,dt,\qquad j\in\mathbb Z.
\]
The coefficients are real and satisfy $c_{-j}=c_j$. They obey the recurrence
\[
 c_{j+1}=\frac{j-p/2}{j+1+p/2}\,c_j\qquad(j\ge0).
\]
If $p$ is not an even integer, then $c_j\ne0$ and
$|c_j|\asymp_p(1+|j|)^{-(p+1)}$ for every $j\in\mathbb Z$.

For $p=2k$ with $k$ a positive integer, $c_j\ne0$ precisely for
\[
 j=-k,-k+1,\ldots,0,\ldots,k-1,k.
\]
\end{lemma}
\begin{proof}
\begingroup
The kernel $k_p(t)=|1-e^{\iu t}|^p$ is real and even, so
$c_{-j}=\overline{c_j}=c_j$. Substitute $u=t-\pi$ and use the
$2\pi$-periodicity of the integrand to obtain
\[
\begin{aligned}
 c_j
 &=\frac1{2\pi}\int_{-2\pi}^{0}
   |1-e^{\iu (u+\pi)}|^p e^{-\iu  j(u+\pi)}\,du\\
 &=\frac{(-1)^j}{2\pi}\int_{-\pi}^{\pi}
   |1+e^{\iu  u}|^p e^{-\iu  ju}\,du .
\end{aligned}
\]
Next set $u=2v$. Use $|1+e^{2\iu  v}|=2|\cos v|$ and the fact that the
sine term integrates to zero on the symmetric interval. Renaming
the integration variable gives
\[
\begin{aligned}
 c_j
 &=\frac{(-1)^j2^p}{\pi}\int_{-\pi/2}^{\pi/2}|\cos v|^p e^{-2\iu jv}\,dv\\
 &=\frac{(-1)^j2^p}{\pi}I_j,\qquad
 I_j=\int_{-\pi/2}^{\pi/2}\cos^p u\,\cos(2ju)\,du .
\end{aligned}
\]

For $j\ge0$, differentiating $\cos^{p+1}u\,\sin((2j+1)u)$ gives
\[
\begin{aligned}
 &\frac{d}{du}\bigl[\cos^{p+1}u\,\sin((2j+1)u)\bigr]\\
 &\quad=-(p+1)\cos^p u\,\sin u\,\sin((2j+1)u)
       +(2j+1)\cos^{p+1}u\,\cos((2j+1)u).
\end{aligned}
\]
The function vanishes at $u=\pm\pi/2$. Integrating the derivative gives
\[
\begin{aligned}
 0
 &=
 -(p+1)\int_{-\pi/2}^{\pi/2}
    \cos^p u\,\sin u\,\sin((2j+1)u)\,du\\
 &\quad +(2j+1)\int_{-\pi/2}^{\pi/2}
    \cos^p u\,\cos u\,\cos((2j+1)u)\,du .
\end{aligned}
\]
The product-to-sum identities give
\[
\begin{aligned}
 \sin u\,\sin((2j+1)u)
 &=\tfrac12\bigl(\cos(2ju)-\cos((2j+2)u)\bigr),\\
 \cos u\,\cos((2j+1)u)
 &=\tfrac12\bigl(\cos(2ju)+\cos((2j+2)u)\bigr).
\end{aligned}
\]
Substitution in the integrated identity yields
\[
 0=-\frac{p+1}{2}(I_j-I_{j+1})
    +\frac{2j+1}{2}(I_j+I_{j+1}),
 \qquad
 (2j+p+2)I_{j+1}=(p-2j)I_j .
\]
The relation between $c_j$ and $I_j$ then gives
\[
\begin{aligned}
 c_{j+1}
 &=\frac{(-1)^{j+1}2^p}{\pi}I_{j+1}
 =\frac{2j-p}{2j+p+2}\,\frac{(-1)^j2^p}{\pi}I_j\\
 &=\frac{j-p/2}{j+1+p/2}\,c_j,\qquad j\ge0.
\end{aligned}
\]

If $p$ is not an even integer, neither the numerator nor the denominator
in the recurrence vanishes for integers $j\ge0$. Since
$c_0=\frac1{2\pi}\int_{-\pi}^{\pi}|1-e^{\iu t}|^p\,dt>0$,
the recurrence and symmetry give $c_j\ne0$ for every $j\in\mathbb Z$.
As $j\to\infty$, the recurrence factor satisfies
\[
 \frac{c_{j+1}}{c_j}=\frac{j-p/2}{j+1+p/2}
 =1-\frac{p+1}{j}+O_p(j^{-2}).
\]
For the decay rate, expand the recurrence as a product and use the
gamma function recurrence \cite[(5.5.1)]{DLMF} to obtain, for $j\ge1$,
\[
 c_j=c_0\prod_{m=0}^{j-1}\frac{m-p/2}{m+1+p/2}
 =c_0\frac{\Gamma(j-p/2)}{\Gamma(-p/2)}
      \frac{\Gamma(1+p/2)}{\Gamma(j+1+p/2)} .
\]
Here the recurrence extends $\Gamma$ to negative nonintegral arguments. Since $p/2$ is not an integer, none of the factors encounters a pole. The asymptotic formula for ratios of gamma functions \cite[(5.11.12)]{DLMF} gives
$\Gamma(j-p/2)/\Gamma(j+1+p/2)\sim j^{-(p+1)}$.
Hence $|c_j|\sim \kappa_p j^{-(p+1)}$, where
$\kappa_p=c_0|\Gamma(1+p/2)/\Gamma(-p/2)|>0$. Symmetry and the nonvanishing
of the remaining finitely many coefficients give
$|c_j|\asymp_p(1+|j|)^{-(p+1)}$.

If $p=2k$, the recurrence factor is $(j-k)/(j+1+k)$. It is nonzero
for $0\le j<k$, so $c_0,\ldots,c_k$ are nonzero. At $j=k$ the numerator
vanishes, and $c_{k+1}=0$. Further applications of the recurrence give
$c_j=0$ for $j>k$. By $c_{-j}=c_j$, the nonzero indices are exactly
$-k,\ldots,k$.\par
\endgroup
\end{proof}
When $p$ is not an even integer, the potential also controls the distribution of the phases. Equip the circle with geodesic distance in radians. For probability measures $\nu,\sigma$ write
\[
 W_1(\nu,\sigma)=\sup_{\operatorname{Lip}(f)\le1}\left|\int f\,d(\nu-\sigma)\right|,
\]
the Kantorovich--Rubinstein formula for the $1$-Wasserstein distance, where $f$ ranges over real-valued $1$-Lipschitz functions on $\T$. Graham \cite{Graham} uses Fourier coefficients to estimate the Wasserstein distance between a probability measure on the circle and the uniform probability measure. We estimate this distance using either one-sided deviation of $P_\nu$ from its mean.

\begin{theorem}\label{th:inverse}
Let $1\le p<\infty$ and suppose that $p$ is not an even integer. For any probability measure $\nu$ on $\T$ put
\[
 D_+(\nu)=\max P_\nu-b_p^p,\qquad D_-(\nu)=b_p^p-\min P_\nu .
\]
There is a constant $C_p$ such that
\begin{equation}\label{eq:transport}
 W_1(\nu,m)\le C_p\min\{D_+(\nu),D_-(\nu)\}^{1/(p+1)}.
\end{equation}
No larger exponent works uniformly, even on atomic probability measures. In particular, for $n\ge2$ and the gap $\Delta_{p,n}$ defined above,
\begin{equation}\label{eq:rate}
 a_p n^{-(p+1)}\le\Delta_{p,n}\le A_p n^{-(p+1)}
\end{equation}
where $0<a_p\le A_p<\infty$ depend only on $p$.
\end{theorem}
\begin{proof}
Write $F=P_\nu-b_p^p$, and take all function norms in this proof with respect to $m$. Since $\int_{\T}F\,dm=0$, the positive and negative parts of $F$ have the same integral. They are bounded pointwise by $D_+(\nu)$ and $D_-(\nu)$, respectively. It follows that
\[
 \|F\|_1\le2\min\{D_+(\nu),D_-(\nu)\}.
\]
We first prove that for every integer $N\ge2$,
\begin{equation}\label{eq:Wsplit}
 W_1(\nu,m)\le C_p\bigl(N^{-1}+N^p\|F\|_1\bigr).
\end{equation}

\smallskip
\indent\ProofStep{1}{The convolution kernel.}
Fix a smooth even cutoff $\chi$ equal to $1$ on $[-2,2]$ and $0$ outside $[-3,3]$. Define the trigonometric polynomial $K_N$ by
\[
 \widehat K_N(0)=0,\qquad
 \widehat K_N(j)=\frac{\chi(j/N)}{\iu j c_j}\quad(j\ne0),
\]
where $c_j$ are the coefficients from Lemma~\ref{lem:fourier}. In what follows $C_p$ may change from line to line. It depends only on $p$, with $\chi$ fixed. Set $d_0=0$ and $d_j=(\iu j c_j)^{-1}$ for $j\ne0$. The lemma gives $|d_j|\le C_p|j|^p$. For integers $j>p/2$ it also gives
\[
 \frac{d_{j+1}}{d_j}
 =\frac{j(j+1+p/2)}{(j+1)(j-p/2)}
 =1+O_p(j^{-1}).
\]
Thus $|d_{j+1}-d_j|\le C_p(1+|j|)^{p-1}$ for these $j$. The relation $d_{-j}=-d_j$ and an enlarged constant for the finitely many remaining indices extend the bound to all $j\in\mathbb Z$.

Put $e_j=\widehat K_N(j)=\chi(j/N)d_j$. By the mean value theorem,
\[
 |e_j-e_{j-1}|
 \le |\chi(j/N)|\,|d_j-d_{j-1}|
      +\frac{\|\chi'\|_\infty}{N}|d_{j-1}|.
\]
The left-hand side vanishes for $|j|>3N+1$. In the range $|j|\le3N+1$ both terms on the right are bounded by $C_pN^{p-1}$. Parseval's identity, applied to $K_N$ and $(e^{\iu t}-1)K_N$, yields
\[
\begin{aligned}
 \|K_N\|_2^2&=\sum_{j\in\mathbb Z}|e_j|^2\le C_pN^{2p+1},\\
 \|(e^{\iu t}-1)K_N\|_2^2&=\sum_{j\in\mathbb Z}|e_{j-1}-e_j|^2
 \le C_pN^{2p-1}.
\end{aligned}
\]
Let $g_N(t)=1+N^2|e^{\iu t}-1|^2$. Since
$|e^{\iu t}-1|\ge2|t|/\pi$ for $|t|\le\pi$, the substitution $u=Nt$ gives $\int_{\T}g_N^{-1}\,dm\le C/N$. Weighted Cauchy--Schwarz now gives
\[
 \|K_N\|_1^2
 \le \left(\int_{\T}g_N^{-1}\,dm\right)\int_{\T}g_N|K_N|^2\,dm
 \le \frac{C}{N}\bigl(\|K_N\|_2^2+N^2\|(e^{\iu t}-1)K_N\|_2^2\bigr)
 \le C_pN^{2p}.
\]

\smallskip
\indent\ProofStep{2}{Smoothing the Lipschitz test function.}
For $\operatorname{Lip}(f)\le1$, set $f_N=J_N*f$, where
\[
 \Phi_N(t)=\frac1N\left|\sum_{j=0}^{N-1}e^{\iu jt}\right|^2,
 \qquad J_N(t)=\frac{\Phi_N(t)^2}{\int_{\T} \Phi_N^2\,dm}.
\]
Here $J_N$ is nonnegative, has integral one, and has degree at most $2N-2$ \cite[Eq.~(12)]{DDW}. The geometric sum and the chord bound give
$\Phi_N(t)\le C\min\{N,1/(Nt^2)\}$ for $0<|t|\le\pi$. The coefficient of $e^{\iu jt}$ in $\Phi_N$ is $1-|j|/N$ for $|j|<N$ and zero otherwise. Hence $\int \Phi_N^2\,dm=\sum_{|j|<N}(1-|j|/N)^2\asymp N$. Splitting the integral at $1/N$ gives
\[
 \int_{-\pi}^{\pi}|t|J_N(t)\,dm(t)
 \le C\left(N\int_0^{1/N} t\,dt+N^{-3}\int_{1/N}^\pi t^{-3}\,dt\right)
 \le C/N.
\]
It follows from the Lipschitz bound that $\|f_N-f\|_\infty\le C/N$. Convolution with the nonnegative kernel of mass one preserves the Lipschitz bound, so the trigonometric polynomial $f_N$ satisfies $\|f_N'\|_\infty\le1$.

At every nonzero frequency of $f_N$ one has $\chi(j/N)=1$, so
$\widehat{K_N*f_N'}(j)=\widehat f_N(j)/c_j$ there. Since the kernel is bounded and $\nu$ is finite, Fubini's theorem gives $\widehat F(j)=c_j\widehat\nu(j)$ for $j\ne0$. Using $c_{-j}=c_j$ and summing over the finitely many frequencies of $f_N$, we obtain
\[
\begin{aligned}
 \int_{\T} F(K_N*f_N')\,dm
 &=\sum_{0<|j|\le2N-2}\widehat F(-j)\frac{\widehat f_N(j)}{c_j}\\
 &=\sum_{0<|j|\le2N-2}\widehat\nu(-j)\widehat f_N(j)
 =\int_{\T} f_N\,d(\nu-m).
\end{aligned}
\]
Since both $\nu$ and $m$ have mass one, the convolution bound gives
\[
\begin{aligned}
 \left|\int_{\T}f\,d(\nu-m)\right|
 &\le2\|f-f_N\|_\infty+\|F\|_1\|K_N*f_N'\|_\infty\\
 &\le2\|f-f_N\|_\infty+\|F\|_1\|K_N\|_1\|f_N'\|_\infty
 \le C_p(N^{-1}+N^p\|F\|_1).
\end{aligned}
\]
Taking the supremum over $f$ in the Kantorovich--Rubinstein formula \cite[Section~2, case $p=1$]{Graham} proves \eqref{eq:Wsplit}.

\smallskip
\indent\ProofStep{3}{Choice of $N$.}
For $0<\|F\|_1\le1$, choose an integer $N\ge2$ comparable to $\|F\|_1^{-1/(p+1)}$. Both terms in \eqref{eq:Wsplit} are then bounded by $C_p\|F\|_1^{1/(p+1)}$. For $F=0$ let $N$ tend to infinity in \eqref{eq:Wsplit}. For $\|F\|_1>1$ use $W_1(\nu,m)\le\pi\le\pi\|F\|_1^{1/(p+1)}$, since the circle has geodesic diameter $\pi$. The bound for $\|F\|_1$ now gives \eqref{eq:transport}.

\smallskip
\indent\ProofStep{4}{Sharpness of the exponent.}
Suppose $\nu$ is supported on $r\le n$ points. Let $L_1,\ldots,L_r$ be the lengths of the gaps between consecutive support points, taking $L_1=2\pi$ if $r=1$. The distance to the support is a $1$-Lipschitz test function and has integral zero against $\nu$. On a gap of length $L_\ell$, its arclength integral is $\int_0^{L_\ell}\min(s,L_\ell-s)\,ds=L_\ell^2/4$. Since $\sum_{\ell=1}^r L_\ell=2\pi$, Cauchy--Schwarz yields
\[
 W_1(\nu,m)\ge\frac1{8\pi}\sum_{\ell=1}^r L_\ell^2
 \ge\frac{\pi}{2r}\ge\frac{\pi}{2n}.
\]
For the uniform measure $\sigma_n$ on the $n$th roots of unity, the matching upper bound follows by sending the Haar mass of each arc of length $2\pi/n$, centered at a node, to that node. Each arc contributes its integral of the distance to the midpoint, and the total cost is $\pi/(2n)$.

The root-of-unity average gives $\widehat{\sigma_n}(j)=1$ for $n\mid j$ and $0$ otherwise. By Lemma~\ref{lem:fourier}, the Fourier series of the kernel is absolutely convergent, and therefore
\[
 \|P_{\sigma_n}-b_p^p\|_\infty
 \le2\sum_{j=1}^\infty |c_{jn}|
 \le C_p n^{-(p+1)}\sum_{j=1}^\infty j^{-(p+1)}
 \le C_p n^{-(p+1)} .
\]
For all $\nu\in\PP_n$, the lower bound for $W_1$ and \eqref{eq:transport} give
$\min\{D_+(\nu),D_-(\nu)\}\ge \bigl(\pi/(2C_p n)\bigr)^{p+1}$. Combining the two estimates for $\sigma_n$ gives
\begin{equation}\label{eq:sharpseq}
 W_1(\sigma_n,m)=\frac{\pi}{2n},\qquad
 D_+(\sigma_n)\asymp_p n^{-(p+1)},\qquad D_-(\sigma_n)\asymp_p n^{-(p+1)}.
\end{equation}
An estimate with exponent $\alpha>1/(p+1)$ would imply
$n^{-1}\le C n^{-\alpha(p+1)}$ for all $n$, which is impossible as $n\to\infty$.

\smallskip
\indent\ProofStep{5}{The Jarosz constant gap.}
Theorem~\ref{th:blocks} gives
\[
\begin{aligned}
 \lambda(X_{p,n})^p-b_p^p
 &=\min_{\nu\in\PP_n}D_+(\nu) &&(1\le p<2),\\
 b_p^p-\mu(X_{p,n})^p
 &=\min_{\nu\in\PP_n}D_-(\nu) &&(p>2).
\end{aligned}
\]
Step~4 bounds both deviations from below for every $\nu\in\PP_n$ and from above for $\nu=\sigma_n$. To pass from powers to norms, note that $1\le b_p\le2$ by $1=|\int_\T(1-z)\,dm(z)|\le b_p$ and the triangle inequality. For $p<2$ we have $b_p\le\lambda(X_{p,n})\le2$, and for $p>2$ we have $2^{1/p}\le\mu(X_{p,n})\le b_p$ by the disjoint-support example and the mean bound. The mean value theorem on $[1,2]$ gives
$|u-v|\le|u^p-v^p|\le p2^{p-1}|u-v|$. Thus the bounds for the differences of $p$th powers give \eqref{eq:rate} with constants depending only on $p$.
\end{proof}

For instance, $b_3-\mu(\ell_3^n)\asymp n^{-4}$. The exact formula for $p=1$ in Theorem~\ref{th:ends} gives $\lambda(\ell_1^n)-4/\pi\sim\pi/(6n^2)$.
\section{Extremal pairs in Hilbert-valued function spaces}
\label{sec:bochner}

Fix $1\le p<\infty$. Let $(\Omega,\mathcal A,\tau)$ be a $\sigma$-finite measure space, let $H$ be a nonzero complex Hilbert space, and let $Y=L^p(\Omega;H)$ be the Bochner space of $p$-integrable $H$-valued functions. Assume that $\Omega$ admits arbitrarily many pairwise disjoint measurable sets of finite positive measure. We also consider a countably infinite $\ell_p$-sum of nonzero complex Hilbert spaces, which need not be identical.

Write $\lambda_n=\lambda(\ell_p^n)$ and $\mu_n=\mu(\ell_p^n)$. The coordinate inclusions show that $\lambda_n$ is nonincreasing and $\mu_n$ is nondecreasing. Each of the two spaces $Z$ under consideration contains an isometric copy of $\ell_p^n$ for every $n$. In $Y$, use normalized indicators of disjoint sets times a fixed unit vector of $H$. In the countable sum, choose one unit vector in each of the first $n$ summands. Thus $\lambda(Z)\le\lim_n\lambda_n$ and $\mu(Z)\ge\lim_n\mu_n$.

Conversely, approximate any $x,y\in S_Z$ in norm by unit pairs $x_r,y_r$. In $Y$, take simple approximants supported on sets of finite measure, refine their level sets to a common disjoint family $A_1,\ldots,A_s$ of finite positive measure, and normalize each approximant. The map
\[
 \sum_{j=1}^s u_j\mathbf1_{A_j}
 \longmapsto \bigl(\tau(A_j)^{1/p}u_j\bigr)_{j=1}^s
\]
is an isometry onto an $\ell_p$-sum of $s$ copies of $H$. In the countable sum, truncate both vectors at the same index and normalize. In either case we may pad by zeros so that the finite sum has at least two summands. Theorem~\ref{th:blocks} bounds the phase maximum of each approximating pair below by $\lim_n\lambda_n$ and its phase minimum above by $\lim_n\mu_n$. Since
\[
 \sup_{\zeta\in\T}\bigl|\|x_r+\zeta y_r\|-\|x+\zeta y\|\bigr|
 \le\|x_r-x\|+\|y_r-y\|\longrightarrow0,
\]
both bounds pass to the original pair. Taking the infimum and supremum gives the reverse inequalities. Thus in both settings
\begin{equation}\label{eq:infinity}
 (\lambda,\mu)=
 \begin{cases}
 (b_p,2^{1/p}),&1\le p\le2,\\
 (2^{1/p},b_p),&2\le p<\infty ,
 \end{cases}
\end{equation}
by Theorems~\ref{th:blocks} and~\ref{th:inverse} and Proposition~\ref{prop:even}. At $p=2$ the space is Hilbert.

For $p\ne2$ we now describe the pairs giving the entry $b_p$ in \eqref{eq:infinity}. Given $x,y\in S_Y$, write $a=\|x(\cdot)\|$, $b=\|y(\cdot)\|$, $w=(a^p+b^p)/2$ and $d\gamma=w\,d\tau$. Then $\gamma$ is a probability measure. Define $h=2|\langle x,y\rangle|/(a^2+b^2)$ wherever $a^2+b^2>0$, and set it to zero elsewhere. Take $q=\langle x,y\rangle$ pointwise. The measurable phase used below is
\begin{equation}\label{eq:phasechoice}
 z=-q/|q|\quad(q\ne0),\qquad z=1\quad(q=0).
\end{equation}
Since the inner product is linear in its first variable, its cross term is $2\RealPart(e^{-\iu t}q)$. For every $t$ this gives
\begin{equation}\label{eq:phasehilbert}
 \|x+e^{\iu t}y\|_H^2=a^2+b^2+2\RealPart(e^{-\iu t}q)
 =(a^2+b^2)\bigl(1-h\RealPart(e^{\iu t}\bar z)\bigr).
\end{equation}
Write $\rho=z_\#\gamma$ for the distribution of this phase under $\gamma$.

\begin{theorem}\label{th:att}
Let $1\le p<\infty$, $p\ne2$. A pair $x,y\in S_Y$ attains the value $b_p$ in \eqref{eq:infinity} exactly when $y=-\bar z x$ almost everywhere and the following condition holds:
\[
 \begin{cases}
 \rho=m, &p\text{ is not an even integer},\\
 \widehat\rho(j)=0\quad(1\le j\le k),&p=2k,\ k\ge2.
 \end{cases}
\]
For every such extremal pair, the map $a_0+b_0 z'\mapsto a_0x+b_0y$ is an isometry from $E_p\subset L^p(\T,m)$ into $Y$, where $z'$ is the coordinate function on $\T$. The complementary value $2^{1/p}$ equals $\mu(Y)$ for $1\le p<2$ and $\lambda(Y)$ for $2<p<\infty$. A unit pair attains this value exactly when $\|x(\cdot)\|\,\|y(\cdot)\|=0$ almost everywhere.
\end{theorem}
\begin{proof}
Write $h_0=\int_\Omega h\,d\gamma$. When $h_0>0$, put $\nu=z_\#(h\,d\gamma/h_0)$, a probability measure on $\T$. Define the deficit in $p$th powers by
\[
 e(x,y)=
 \begin{cases}
 \max_t\|x+e^{\iu t}y\|_Y^p-b_p^p,&p<2,\\
 b_p^p-\min_t\|x+e^{\iu t}y\|_Y^p,&p>2 .
 \end{cases}
\]
To obtain the pointwise estimate used in Theorem~\ref{th:blocks}, write the factor in \eqref{eq:phasehilbert} as
\[
 1-h\RealPart(e^{\iu t}\bar z)=(1-h)+\frac h2|1-e^{\iu t}\bar z|^2.
\]
Concavity of $u^{p/2}$ for $p<2$, together with
$(a^2+b^2)^{p/2}\ge 2^{p/2}w$, gives
\[
 \|x+e^{\iu t}y\|_H^p
 \ge w\bigl((1-h)2^{p/2}+h|1-e^{\iu t}\bar z|^p\bigr).
\]
For $p>2$, convexity reverses both inequalities. Integrating over $\Omega$ replaces the right-hand side by $(1-h_0)2^{p/2}+h_0P_\nu(t)$, with the second term interpreted as zero for $h_0=0$. Take the maximum for $p<2$ and the minimum for $p>2$. To compare the resulting bounds with $b_p^p$, apply the strict form of Jensen's inequality to the nonconstant function $t\mapsto |1-e^{\iu t}|^2$, whose mean is $2$. This gives $b_p^p<2^{p/2}$ for $p<2$ and $b_p^p>2^{p/2}$ for $p>2$. Consequently,
\begin{equation}\label{eq:balance}
 e(x,y)\ge |2^{p/2}-b_p^p|(1-h_0)
 +h_0\begin{cases}\max P_\nu-b_p^p,&p<2,\\
 b_p^p-\min P_\nu,&p>2 .
 \end{cases}
\end{equation}
Here again the term multiplied by $h_0$ is zero when $h_0=0$. Otherwise the two deviations are nonnegative because $P_\nu$ has mean $b_p^p$.

\smallskip
\indent\ProofStep{1}{Necessary conditions for attaining $b_p$.}
If $(x,y)$ attains $b_p$, then $e(x,y)=0$. Since both terms in \eqref{eq:balance} are nonnegative and $|2^{p/2}-b_p^p|>0$, we have $h_0=1$. Thus $\int_\Omega(1-h)\,d\gamma=0$, and $0\le h\le1$ gives $h=1$ $\gamma$-almost everywhere. At these points,
\[
 a^2+b^2=2|q|\le2ab\le a^2+b^2 .
\]
Equality yields $a=b>0$ on the nonzero support and equality in Cauchy--Schwarz yields $y=\eta x$ with $|\eta|=1$. Linearity in the first variable gives $q=\bar\eta\|x\|_H^2$. Hence \eqref{eq:phasechoice} gives $z=-\bar\eta$ and $y=-\bar z x$. Because $d\gamma=w\,d\tau$ with $w>0$ on $\{a^2+b^2>0\}$, the relation holds $\tau$-almost everywhere there. On $\{w=0\}$ both functions vanish.

We now have $d\gamma=\|x\|_H^p\,d\tau$ and $\nu=\rho$. Integrating the pointwise norm using the pushforward $\rho=z_\#\gamma$ gives
\[
\begin{aligned}
 \|x+e^{\iu t}y\|_Y^p
 &=\int_\Omega\|x(\omega)\|_H^p|1-e^{\iu t}\overline{z(\omega)}|^p\,d\tau(\omega)\\
 &=\int_{\T}|1-e^{\iu t}\bar z|^p\,d\rho(z)=P_\rho(t).
\end{aligned}
\]
The same identity holds whenever $y=-\bar z x$ almost everywhere. The mean of $P_\rho$ is
\[
 \int_{\T}P_\rho(t)\,dm(t)
 =\int_{\T}\left(\int_{\T}|1-e^{\iu t}\bar z|^p\,dm(t)\right)d\rho(z)
 =b_p^p
\]
by Fubini's theorem and rotation invariance of $m$. For $p<2$, attainment means $\max_t P_\rho(t)=b_p^p$. For $p>2$, it means $\min_t P_\rho(t)=b_p^p$. In either case continuity and the mean identity give $P_\rho(t)\equiv b_p^p$.

The Fourier coefficients of $P_\rho$ are
\[
 \widehat{P_\rho}(j)=c_j\widehat\rho(j),\qquad j\in\mathbb Z,
\]
where $c_j$ are the Fourier coefficients of $k_p(t)=|1-e^{\iu t}|^p$.

\smallskip
\indent\ProofCase{1}{$p$ is not an even integer.}
By Lemma~\ref{lem:fourier}, $c_j\ne0$ for every $j\ne0$. Thus $P_\rho$ is constant if and only if
\[
 \widehat\rho(j)=0,\qquad j\ne0.
\]
Since $\widehat\rho(0)=1$, this is equivalent to $\rho$ and Haar measure $m$ having the same integrals on trigonometric polynomials. By uniform density in $C(\T)$ \cite[Chapter~2, Corollary~5.4]{SSFA}, this condition is equivalent to $\rho=m$.

\smallskip
\indent\ProofCase{2}{$p=2k$ with $k\ge2$.}
The kernel has the expansion
\[
 |1-e^{\iu t}|^{2k}=\sum_{j=-k}^{k}c_j e^{\iu jt},
 \qquad c_j\ne0\quad (|j|\le k).
\]
Since $\rho$ is a real measure, $\widehat\rho(-j)=\overline{\widehat\rho(j)}$. Hence $P_\rho$ is constant if and only if
\[
 \widehat\rho(j)=\int_{\T}\bar z^{\,j}\,d\rho(z)=0,
 \qquad 1\le j\le k.
\]
In both cases, when the coefficients at all nonzero frequencies vanish, Fourier uniqueness for continuous functions \cite[Chapter~2, Corollary~5.3]{SSFA} gives the constancy of $P_\rho$.

\smallskip
\indent\ProofStep{2}{The isometric embedding.}
Let $a_0,b_0\in\C$. From $y=-\bar z x$ and $\rho=z_\#\gamma$, we obtain
\[
\begin{aligned}
 \|a_0x+b_0y\|_Y^p
 &=\int_\Omega\|x(\omega)\|_H^p
       |a_0-b_0\overline{z(\omega)}|^p\,d\tau(\omega)\\
 &=\int_{\T}|a_0-b_0\bar z|^p\,d\rho(z).
\end{aligned}
\]
If $p$ is not an even integer, then $\rho=m$. If $p=2k$, the integrand
$(a_0-b_0\bar z)^k(\bar a_0-\bar b_0z)^k$ is a trigonometric polynomial of degree at most $k$. Since the first $k$ moments of $\rho$ vanish and $\rho(\T)=1$, its integrals against $\rho$ and $m$ agree.

In either case, the change of variables $z'=-\bar z$ preserves Haar measure, since it is conjugation followed by rotation through $\pi$. Thus
\[
\begin{aligned}
 \|a_0x+b_0y\|_Y^p
 &=\int_{\T}|a_0-b_0\bar z|^p\,dm(z)\\
 &=\int_{\T}|a_0+b_0z'|^p\,dm(z').
\end{aligned}
\]
This proves the asserted isometry.

\smallskip
\indent\ProofStep{3}{Sufficient conditions for attaining $b_p$.}
If $y=-\bar z x$ almost everywhere and the specified condition on $\rho$ holds, the preceding Fourier calculation gives $P_\rho\equiv b_p^p$. The phase-norm identity then yields $\|x+e^{\iu t}y\|_Y=b_p$ for every $t$, so the pair attains $b_p$.

\smallskip
\indent\ProofStep{4}{Attainment of $2^{1/p}$.}
To compare the phase mean with the two extrema, average the Hilbert-space square in \eqref{eq:phasehilbert} first. Its cross term has mean zero, so Jensen's inequality for $u\mapsto u^{p/2}$ bounds the pointwise phase mean of the $p$th power by $(a^2+b^2)^{p/2}$ from above for $p<2$ and from below for $p>2$. Also, $(a^2+b^2)^{p/2}\le a^p+b^p$ for $p<2$, with the reverse inequality for $p>2$. The integrand is jointly measurable and bounded by $(a+b)^p\le 2^{p-1}(a^p+b^p)\in L^1(\tau)$. Thus Fubini applies. For a pair attaining $\mu(Y)=2^{1/p}$ when $p<2$, we obtain
\[
\begin{aligned}
 2=\min_t\|x+e^{\iu t}y\|_Y^p
 &\le\int_{\T}\|x+e^{\iu t}y\|_Y^p\,dm(t)\\
 &\le\int_\Omega(a^2+b^2)^{p/2}\,d\tau
 \le\int_\Omega(a^p+b^p)\,d\tau=2 .
\end{aligned}
\]
For a pair attaining $\lambda(Y)=2^{1/p}$ when $p>2$, the corresponding chain is
\[
\begin{aligned}
 2=\max_t\|x+e^{\iu t}y\|_Y^p
 &\ge\int_{\T}\|x+e^{\iu t}y\|_Y^p\,dm(t)\\
 &\ge\int_\Omega(a^2+b^2)^{p/2}\,d\tau
 \ge\int_\Omega(a^p+b^p)\,d\tau=2 .
\end{aligned}
\]
In both cases the pointwise ordered functions $(a^2+b^2)^{p/2}$ and $a^p+b^p$ have the same integral. They therefore agree almost everywhere. When $a,b>0$, the two numbers $a^2/(a^2+b^2)$ and $b^2/(a^2+b^2)$ lie in $(0,1)$, and raising them to $p/2\ne1$ strictly changes their sum from $1$. Pointwise equality thus holds exactly when $ab=0$. Conversely, if $ab=0$ almost everywhere, then for every $\zeta\in\T$,
\[
 \|x+\zeta y\|_Y^p=\|x\|_Y^p+\|y\|_Y^p=2.
\]
Thus $\|x+\zeta y\|_Y=2^{1/p}$ for every $\zeta\in\T$, as required.
\end{proof}

\begin{corollary}\label{cor:atomic}
If $1\le p<\infty$ and $p$ is not an even integer, the value $b_p$ is attained in $Y$ exactly when $\Omega$ contains a measurable set of finite positive measure on which the restricted measure is nonatomic. In particular $\ell_p$ and $L^p[0,1]$ have the same Jarosz constants but differ in attainment. For $p=2k$ with integer $k\ge2$, $k+1$ disjoint sets of finite positive measure suffice to attain $b_p$. Both constants are attained in every countably infinite $\ell_{2k}$-sum of nonzero complex Hilbert spaces.
\end{corollary}
\begin{proof}
We use the notation of Theorem~\ref{th:att}. If $y=-\bar z x$ almost everywhere, then $d\gamma=\|x(\omega)\|_H^p\,d\tau(\omega)$ and the phase distribution is $\rho=z_\#\gamma$. When $p$ is not an even integer, attainment of $b_p$ requires $\rho=m$. For $p=2k\ge4$, the corresponding moment condition is $\widehat\rho(j)=0$ for $1\le j\le k$.

\smallskip
\indent\ProofCase{1}{$p$ is not an even integer.}
\indent\ProofSubheading{Necessity.}
Suppose that a unit pair $(x,y)$ attains $b_p$. By Theorem~\ref{th:att}, we have $\rho=z_\#\gamma=m$, and $\gamma\ll\tau$. On each $\tau$-atom $B$, the measurable phase $z$ is $\tau$-almost everywhere equal to some $\zeta_B\in\T$. Indeed, partition the circle into successively finer dyadic arcs. At each level exactly one arc has preimage of full measure in $B$. The intersection of these preimages still has full measure in $B$, and its image contains at most one point. By absolute continuity, $z=\zeta_B$ also holds $\gamma$-almost everywhere on $B$. It follows that
\[
 0=m(\{\zeta_B\})=\rho(\{\zeta_B\})\ge\gamma(B).
\]
Thus every $\tau$-atom has zero $\gamma$-mass.

Choose an increasing exhaustion $\Omega_n$ of $\Omega$ by sets of finite measure. Each atom intersects some $\Omega_n$ in a set of positive measure and hence is contained there up to a null set. Distinct classes of atoms modulo null sets are pairwise disjoint up to null sets. For fixed $n,r\ge1$, at most $r\tau(\Omega_n)$ such classes are represented in $\Omega_n$ by atoms of measure at least $1/r$. Varying $n$ and $r$ shows that there are at most countably many classes. Remove one representative of each class and denote the remaining set by $B_0$. The restriction of $\tau$ to $B_0$ is nonatomic, and $\gamma(B_0)=1$. Since $\gamma\ll\tau$, we have $\tau(B_0)>0$. Some $A=B_0\cap\Omega_n$ has positive measure, giving the required nonatomic set of finite positive measure.

\smallskip
\indent\ProofSubheading{Sufficiency.}
Suppose that $A$ is such a set. Let $d\tau_A=\mathbf 1_A\,d\tau$ and
$d\gamma_0=d\tau_A/\tau(A)$. We first justify the equal-mass partitions used below. In a finite nonatomic measure space, repeatedly splitting a set of positive measure into two sets of positive measure and retaining the smaller positive-measure part gives subsets of arbitrarily small positive measure. Given a measurable set $E$ and $0<s<\gamma_0(E)$, choose increasing subsets $B_n\subset E$ of measure at most $s$, starting from the empty set. If the current measure is less than $s$, add a subset of $E\setminus B_n$ whose measure is at most the remaining deficit and at least half the supremum of such measures. If the union still had measure less than $s$, the residual set in $E$ would contain a subset with positive measure no greater than the final deficit. That subset would be admissible at every step, giving a fixed positive lower bound for the measure added at each step. This contradicts the bound $s$. In particular, every positive-measure set admits a measurable bisection into equal masses~\cite[Proposition~215D]{FremlinMT2}.

For the existence of a uniform random variable on an atomless probability space, see~\cite[preprint, Lemma~A.1, (i) and (ii)]{RamdasWang}. Here we bisect $A$ recursively. At level $\ell$, let $\varepsilon_\ell(\omega)\in\{0,1\}$ indicate which half contains $\omega$. Set
\[
 U_n(\omega)=\sum_{\ell=1}^n2^{-\ell}\varepsilon_\ell(\omega),
 \qquad U(\omega)=\lim_{n\to\infty}U_n(\omega),
 \qquad z(\omega)=e^{2\pi\iu U(\omega)}\quad(\omega\in A).
\]
Every level-$n$ part has mass $2^{-n}$, so $U_n$ is uniform on the values
$j2^{-n}$ for $0\le j<2^n$. Since $|U-U_n|\le2^{-n}$ and each $g\in C(\T)$ is uniformly continuous, $g(e^{2\pi\iu U_n})$ converges uniformly to $g(z)$. Hence
\[
 \int_A g(z(\omega))\,d\gamma_0(\omega)
 =\lim_{n\to\infty}2^{-n}\sum_{j=0}^{2^n-1}g\bigl(e^{2\pi\iu j/2^n}\bigr)
 =\int_\T g\,dm .
\]
The last equality is the Riemann sum for the circle integral, so $z_\#\gamma_0=m$.

Fix $e\in S_H$, extend $z$ by $1$ outside $A$, and set
\[
 x(\omega)=\tau(A)^{-1/p}\mathbf 1_A(\omega)e,
 \qquad y(\omega)=-\overline{z(\omega)}\,x(\omega).
\]
Then $\|x\|_Y^p=\tau(A)^{-1}\int_A d\tau=1$ and $\|y\|_Y^p=1$ since $|z|=1$.
The induced measure is $d\gamma=d\gamma_0$, so $\rho=z_\#\gamma_0=m$.
On $A$, the identity $\langle x,y\rangle=-z\|x\|_H^2$ identifies $z$ with
the phase in \eqref{eq:phasechoice}. Outside $A$, both phases are $1$.
Theorem~\ref{th:att} now gives attainment of $b_p$.

In particular, counting measure for $\ell_p$ is purely atomic, and Lebesgue measure on $[0,1]$ is nonatomic. Among these two spaces, $b_p$ is attained only in $L^p[0,1]$. The map taking the $i$th coordinate vector to $|I_i|^{-1/p}\mathbf 1_{I_i}$, for pairwise disjoint intervals $I_i\subset[0,1]$ of positive length, embeds $\ell_p$ isometrically into $L^p[0,1]$. The Jarosz constants coincide by \eqref{eq:infinity}.

\smallskip
\indent\ProofCase{2}{$p=2k$ with $k\ge2$.}
Let $p=2k\ge4$ and choose pairwise disjoint measurable sets $A_1,\ldots,A_{k+1}$ with $0<\tau(A_i)<\infty$. Set $\xi=e^{2\pi\iu/(k+1)}$ and $\omega_i=\xi^i$ for $1\le i\le k+1$. Fix $e\in S_H$ and, on each $A_i$, put
\[
 x(\omega)=\bigl((k+1)\tau(A_i)\bigr)^{-1/p}e,
 \qquad z(\omega)=\omega_i .
\]
Set $x=0$ and $z=1$ off the union of the $A_i$, and let $y=-\bar z x$.
As in the preceding construction, $z$ is the phase in \eqref{eq:phasechoice}.
A direct calculation gives
\[
 \|y\|_Y^p=\|x\|_Y^p
 =\sum_{i=1}^{k+1}\int_{A_i}\frac{d\tau}{(k+1)\tau(A_i)}
 =\sum_{i=1}^{k+1}\frac{1}{k+1}=1 .
\]
Each $A_i$ has $\gamma$-mass $1/(k+1)$, so
\[
 \rho=\frac1{k+1}\sum_{i=1}^{k+1}\delta_{\omega_i}.
\]
For $1\le j\le k$ we have $\xi^{-j}\ne1$ and $(\xi^{-j})^{k+1}=1$. The geometric sum gives
\[
 \widehat\rho(j)=\frac1{k+1}\sum_{i=1}^{k+1}\overline{\omega_i}^{\,j}
 =\frac1{k+1}\sum_{i=1}^{k+1}(\xi^{-j})^i=0 .
\]
Thus $(x,y)$ satisfies the moment condition of Theorem~\ref{th:att} and attains $b_p$.

In the countable $\ell_{2k}$-sum, choose unit vectors $e_i\in S_{H_i}$ in the first $k+1$ summands, set $x_i=(k+1)^{-1/p}e_i$ and $y_i=-\overline{\omega_i}x_i$ there, and set all other coordinates to zero. Both vectors have norm one. For every $t$,
\[
 \|x+e^{\iu t}y\|^p
 =\frac1{k+1}\sum_{i=1}^{k+1}|1-e^{\iu t}\overline{\omega_i}|^p
 =P_\rho(t)\equiv b_p^p .
\]
The last equality follows from the vanishing moments and the Fourier criterion in the proof of Theorem~\ref{th:att}. This pair therefore attains $b_p$. If unit vectors $u,v$ are supported in two different summands, then $\|u+e^{\iu t}v\|^p=\|u\|^p+\|v\|^p=2$ for every $t$, so the other constant $2^{1/p}$ is attained as well.
\end{proof}

When $p$ is not an even integer, we can also quantify the phase condition in Theorem~\ref{th:att}. Retain $e(x,y)$, $h_0$ and, when $h_0>0$, $\nu$ from its proof. If $e(x,y)\le1$, then
\[
 \int(1-h)\,d\gamma\le \frac{e(x,y)}{|2^{p/2}-b_p^p|},
 \qquad W_1(\rho,m)\le C_p e(x,y)^{1/(p+1)}.
\]
Put $\alpha=1/(p+1)$ and $d_p=|2^{p/2}-b_p^p|>0$. The first estimate follows directly from \eqref{eq:balance}. For $h_0>0$, let $D$ denote $D_+(\nu)$ if $p<2$ and $D_-(\nu)$ if $p>2$. Then $h_0 D\le e(x,y)$. The measure $\rho-h_0\nu=z_\#((1-h)\,d\gamma)$ is nonnegative and has mass $1-h_0$. By the dual formula for $W_1$ and Theorem~\ref{th:inverse},
\[
\begin{aligned}
 W_1(\rho,m)&\le h_0 W_1(\nu,m)+\pi(1-h_0)\\
 &\le C_p h_0^{1-\alpha}(h_0D)^\alpha+\pi e(x,y)/d_p
 \le C'_p e(x,y)^\alpha .
\end{aligned}
\]
Indeed, for $0<h_0<1$ one normalizes the residual measure and uses the diameter bound $\pi$. For $h_0=1$ the residual measure vanishes. If $h_0=0$, then $e(x,y)\ge d_p$ and the diameter bound alone suffices.

For sharpness, choose $n$ disjoint sets of finite positive measure and use the corresponding isometric copy of $\ell_p^n$. Apply Step~3 of the proof of Theorem~\ref{th:blocks} with $\nu=\sigma_n$. The resulting pair has $h_0=1$ and $\rho=\sigma_n$, and its phase norm to the power $p$ is exactly $P_{\sigma_n}$. Hence $e(x,y)\asymp_p n^{-(p+1)}$ and $W_1(\rho,m)=\pi/(2n)$ by \eqref{eq:sharpseq}. No larger exponent can hold uniformly.

\subsection*{Application to scalar Hardy spaces}
Let $H^p(\T)$ denote the closure of the analytic polynomials in $L^p(\T,m)$~\cite[Sec.~1.3.1 and Cor.~2.1.2(1)]{NikolskiHardy}, where $1\le p<\infty$. The coordinate function is denoted by $z$. For $p\ne2$, we use a sequence of polynomial pairs to approach the complementary value $2^{1/p}$.
\begin{corollary}\label{cor:analytic}
The Jarosz constants of $H^p(\T)$ agree with those of $L^p(\T,m)$ in \eqref{eq:infinity}. The pair $(1,z)$ attains $b_p$. For $p\ne2$, a unit pair in $H^p(\T)$ attains this value exactly when its boundary functions satisfy the phase criterion in Theorem~\ref{th:att}.
\end{corollary}
\begin{proof}
Write $H^p=H^p(\T)$ and $L^p=L^p(\T,m)$ in this proof. The inclusion $H^p\subset L^p$ is isometric, so $S_{H^p}\subset S_{L^p}$. Taking the infimum over unit pairs for $\lambda$ and the supremum over unit pairs for $\mu$ gives
\[
 \lambda(L^p)\le\lambda(H^p),\qquad
 \mu(H^p)\le\mu(L^p).
\]

The functions $f=1$ and $g=z$ are analytic polynomials, and $\|f\|_p=\|g\|_p=1$ because $|z|=1$ and $m(\T)=1$. For every $\zeta\in\T$, rotation invariance of $m$ gives
\[
 \|f+\zeta g\|_p^p
 =\int_{\T}|1+\zeta z|^p\,dm(z)
 =\int_{\T}|1+z|^p\,dm(z)
 =\int_{\T}|1-z|^p\,dm(z)=b_p^p.
\]
If $1\le p<2$, the phase maximum for $(f,g)$ is $b_p$, so
\[
 b_p=\lambda(L^p)\le\lambda(H^p)\le b_p.
\]
If $2<p<\infty$, the phase minimum for $(f,g)$ is $b_p$, so
\[
 b_p\le\mu(H^p)\le\mu(L^p)=b_p.
\]
The values of $\lambda(L^p)$ and $\mu(L^p)$ used above follow from \eqref{eq:infinity}. When $p=2$, that formula gives $\lambda(L^2)=\mu(L^2)=b_2=\sqrt2$. Since both phase extrema for $(f,g)$ equal $b_2$, the inclusion inequalities yield $\lambda(H^2)=\mu(H^2)=\sqrt2$.

To compute the other constant when $p\ne2$, let $N$ be a positive integer and set
\[
 U_N(z)=\left(\frac{1+z}{2}\right)^N,\qquad
 f_N=\frac{U_N}{\|U_N\|_p},\qquad g_N(z)=f_N(-z).
\]
(For the peak function $(1+z)/2$ and its powers, see \cite[Example~3.6]{MortiniRuppSasane}.) The polynomial $U_N$ is nonzero, so $\|U_N\|_p>0$ and $\|f_N\|_p=1$. Since $m$ is invariant under $z\mapsto-z$, we also have $\|g_N\|_p=\|f_N\|_p=1$. Thus $f_N,g_N$ are unit vectors in $H^p$.

Let $A=\{z\in\T:\RealPart z\ge0\}$. On the left semicircle $A^c$,
\[
 \left|\frac{1+z}{2}\right|^2=\frac{1+\RealPart z}{2}\le\frac12.
\]
On the arc $|\arg z|\le\pi/3$ we have $\RealPart z\ge1/2$, so the squared modulus is at least $3/4$. This arc has $m$-measure $1/3$, which gives
\[
 \|U_N\|_p^p\ge\frac13\left(\frac34\right)^{Np/2},
 \qquad
 \int_{A^c}|U_N|^p\,dm\le\left(\frac12\right)^{Np/2}.
\]
Under $z\mapsto-z$, the set $A$ maps to $A^c$ together with the two endpoints, which have $m$-measure zero. The change of variables and the definition of $f_N$ give
\[
 \int_A |g_N|^p\,dm=\int_{A^c}|f_N|^p\,dm
 =\frac{\int_{A^c}|U_N|^p\,dm}{\|U_N\|_p^p}
 \le 3\left(\frac23\right)^{Np/2}.
\]

Put $u_N=f_N\mathbf1_A$ and $v_N=g_N\mathbf1_{A^c}$ in $L^p$. By the preceding estimates,
\[
 \|f_N-u_N\|_p^p=\int_{A^c}|f_N|^p\,dm\longrightarrow0,\qquad
 \|g_N-v_N\|_p^p=\int_A|g_N|^p\,dm\longrightarrow0.
\]
The two truncated functions have norms tending to $1$, since $f_N$ and $g_N$ have norm $1$ and the discarded parts tend to zero in $L^p$. Also, $u_Nv_N=0$ pointwise, so for every $\zeta\in\T$,
\[
 \|u_N+\zeta v_N\|_p^p=\|u_N\|_p^p+\|v_N\|_p^p\longrightarrow2.
\]
In particular, $\|u_N+\zeta v_N\|_p$ is independent of $\zeta$ and tends to $2^{1/p}$. For every $\zeta\in\T$, the reverse triangle inequality and $|\zeta|=1$ give
\[
 \bigl|\|f_N+\zeta g_N\|_p-\|u_N+\zeta v_N\|_p\bigr|
 \le\|f_N-u_N\|_p+\|g_N-v_N\|_p
 \le 2\,3^{1/p}\left(\frac23\right)^{N/2}.
\]
The bound is independent of $\zeta$ and tends to zero. Together with the limit for the truncated pair, it gives uniform convergence of $\|f_N+\zeta g_N\|_p$ to $2^{1/p}$ on $\T$. Both the maximum and the minimum therefore converge to the same limit.
\[
 \lim_{N\to\infty}\max_{\zeta\in\T}\|f_N+\zeta g_N\|_p
 =\lim_{N\to\infty}\min_{\zeta\in\T}\|f_N+\zeta g_N\|_p
 =2^{1/p}.
\]
Each $(f_N,g_N)$ is a unit pair in $H^p$. When $1\le p<2$, the limit of the phase minima gives $\mu(H^p)\ge2^{1/p}$, while $\mu(H^p)\le\mu(L^p)=2^{1/p}$. When $2<p<\infty$, the limit of the phase maxima gives $\lambda(H^p)\le2^{1/p}$, while $\lambda(H^p)\ge\lambda(L^p)=2^{1/p}$. This proves the asserted formula for both constants.

Finally, let $p\ne2$ and $f,g\in S_{H^p}$. Their boundary functions form a unit pair in $L^p$, and $\|f+\zeta g\|_p$ has the same value in the two spaces for every $\zeta\in\T$. For $p<2$ the relevant extremum is the maximum, and for $p>2$ it is the minimum. In either case the pair attains $b_p$ in $H^p$ if and only if its boundary functions attain $b_p$ in $L^p$. Theorem~\ref{th:att}, applied with $Y=L^p(\T,m)$ and $H=\mathbb C$, identifies this last condition with the almost-everywhere phase relation and the corresponding condition on the phase distribution.
\end{proof}

\section{Comparison with classical geometric constants}

The James and Sch\"affer constants of the underlying real space~\cite[p.~189]{TKT} are
\[
 J(X)=\sup_{x,y\in S_X}\min\{\|x+y\|,\|x-y\|\},\qquad
 S(X)=\inf_{x,y\in S_X}\max\{\|x+y\|,\|x-y\|\}.
\]
We recall the proof of $J(X)S(X)=2$ from \cite[Theorem~2, pp.~281--282]{KMT} (see also \cite[p.~104, Theorem~2.5]{GaoLau} and \cite[p.~189, Known Facts~(2)]{TKT}). For real-linearly independent unit vectors $x,y$ put $a=\|x+y\|$, $b=\|x-y\|$, $u=(x+y)/a$ and $v=(x-y)/b$. Set $s=a^{-1}+b^{-1}$ and $d=a^{-1}-b^{-1}$. Then
\[
 u+v=sx+dy,\qquad u-v=dx+sy .
\]
Since $x$ and $y$ have norm one and $s\ge |d|$, the triangle inequality bounds each norm by $s+|d|$, and the reverse triangle inequality bounds it below by $s-|d|$. Consequently
\[
 \frac{2}{\max(a,b)}=s-|d|\le\|u\pm v\|\le s+|d|=\frac{2}{\min(a,b)}.
\]
Both $u$ and $v$ are unit vectors. It follows that $J(X)\ge\min\{\|u+v\|,\|u-v\|\}\ge2/\max(a,b)$ and $S(X)\le\max\{\|u+v\|,\|u-v\|\}\le2/\min(a,b)$. Independent unit pairs are dense among all unit pairs because the underlying real dimension is at least two. Letting $\max(a,b)$ tend to $S(X)$ in the first bound gives $J(X)S(X)\ge2$. Letting $\min(a,b)$ tend to $J(X)$ in the second gives $J(X)S(X)\le2$.

The von Neumann--Jordan constant is
\[
 \CNJ(X)=\sup_{(u,v)\ne(0,0)}
 \frac{\|u+v\|^2+\|u-v\|^2}{2(\|u\|^2+\|v\|^2)}.
\]
For the definition of $\CNJ(X)$, see \cite[p.~282]{KMT} and \cite{ClarksonNJ}. For background on complex convexity, see~\cite{Dil}. For $t\ge0$, the definition of the modulus of complex convexity in~\cite[Eq.~(1.1)]{BlascoPavlovic} gives
\[
 H_\infty^X(t)=\inf_{x,y\in S_X}\max_{|\zeta|=1}\|x+t\zeta y\|-1 ,
 \qquad \lambda(X)=1+H_\infty^X(1).
\]
The general bounds $1\le\lambda(X)\le2$ and $0\le\mu(X)\le2$ follow from the triangle inequality and from $2x=(x+y)+(x-y)$. On the scalar line, item (v) of \cite[p.~298]{Jar} lists $\mu=1$. The definitions \eqref{eq:def} give $(2,0)$, since every unit pair is of the form $y=\alpha x$, $|\alpha|=1$, and the phases $\bar\alpha$ and $-\bar\alpha$ give alignment and cancellation. In a Hilbert space of dimension at least two the squared extrema for a unit pair are $2\pm2|\langle x,y\rangle|$, and an orthogonal pair gives $(\sqrt2,\sqrt2)$. An isometric inclusion $Y\subset X$ gives $\lambda(X)\le\lambda(Y)$ and $\mu(X)\ge\mu(Y)$.

\begin{proposition}\label{prop:compare}
For every nonzero complex Banach space $X$,
\begin{align}
 S(X)&\le\lambda(X)\le\sqrt2\,S(X),&
 \mu(X)&\le J(X),\label{eq:sign}\\
 \lambda(X)&\ge\sqrt{2/\CNJ(X)},&
 \mu(X)&\le\sqrt{2\CNJ(X)}.\label{eq:nj}
\end{align}
Consequently $\lambda(X)\mu(X)\le2\sqrt2$. Both the factor $\sqrt2$ in the upper comparison with $S$ and the product bound are sharp already in complex dimension two.
\end{proposition}
\begin{proof}
Fix $x,y\in S_X$. Since $1,-1\in\T$, we have
\[
\begin{aligned}
 \max_{\zeta\in\T}\|x+\zeta y\|&\ge\max\{\|x+y\|,\|x-y\|\},\\
 \min_{\zeta\in\T}\|x+\zeta y\|&\le\min\{\|x+y\|,\|x-y\|\}.
\end{aligned}
\]
By \eqref{eq:def}, taking the infimum over all unit pairs in the first inequality and the supremum in the second gives
\[
\begin{aligned}
 \lambda(X)&\ge\inf_{x,y\in S_X}\max\{\|x+y\|,\|x-y\|\}=S(X),\\
 \mu(X)&\le\sup_{x,y\in S_X}\min\{\|x+y\|,\|x-y\|\}=J(X).
\end{aligned}
\]

For the upper bound on $\lambda(X)$, put $M_0=\max\{\|x+y\|,\|x-y\|\}$. For each $\zeta\in\T$ we have
\[
 x+\zeta y=\tfrac12(1+\zeta)(x+y)+\tfrac12(1-\zeta)(x-y).
\]
Since $|\zeta|=1$, the Cauchy--Schwarz inequality gives
\[
 (|1+\zeta|+|1-\zeta|)^2
 \le 2\bigl(|1+\zeta|^2+|1-\zeta|^2\bigr)=8.
\]
The triangle inequality now gives
\[
\begin{aligned}
 \|x+\zeta y\|
 &\le \tfrac12|1+\zeta|\,\|x+y\|+\tfrac12|1-\zeta|\,\|x-y\|\\
 &\le \tfrac12\bigl(|1+\zeta|+|1-\zeta|\bigr)M_0\le\sqrt2\,M_0.
\end{aligned}
\]
Maximizing over $\zeta$ and then taking the infimum over $x,y\in S_X$ yields
\[
 \lambda(X)\le\sqrt2\inf_{x,y\in S_X}\max\{\|x+y\|,\|x-y\|\}
 =\sqrt2\,S(X).
\]
This proves \eqref{eq:sign}.

To prove \eqref{eq:nj}, we use the lower and upper circular von Neumann--Jordan constants $c^\circ_{\mathrm{NJ}}(X)$ and $C^\circ_{\mathrm{NJ}}(X)$ introduced in \cite[p.~3, Definition~2.2, Eqs.~(2.1)--(2.3)]{Circ}. They are the infimum and supremum, respectively, of
\[
 \frac{\int_{\T}\|u+\zeta v\|^2\,dm(\zeta)}{\|u\|^2+\|v\|^2},\qquad (u,v)\ne(0,0),
\]
where $m$ is normalized Haar measure on $\T$. Evaluating the quotient defining $\CNJ(X)$ at $(u,0)$ with $u\ne0$ shows that $\CNJ(X)\ge1$. Now fix $(u,v)\ne(0,0)$. For each $\zeta\in\T$, applying the definition of $\CNJ(X)$ to $(u,\zeta v)$ gives
\[
 \frac{\|u+\zeta v\|^2+\|u-\zeta v\|^2}{2}\le \CNJ(X)\bigl(\|u\|^2+\|v\|^2\bigr).
\]
Set $U=u+\zeta v$ and $V=u-\zeta v$. Since $U+V=2u$ and $U-V=2\zeta v$, the vectors $U,V$ cannot both vanish. Applying the definition of $\CNJ(X)$ to $(U,V)$ now gives
\[
\begin{aligned}
 2\bigl(\|u\|^2+\|v\|^2\bigr)
 &=\frac{\|U+V\|^2+\|U-V\|^2}{2}\\
 &\le \CNJ(X)\bigl(\|u+\zeta v\|^2+\|u-\zeta v\|^2\bigr).
\end{aligned}
\]
Combining the two estimates, we obtain
\[
 \frac{\|u\|^2+\|v\|^2}{\CNJ(X)}\le\frac{\|u+\zeta v\|^2+\|u-\zeta v\|^2}{2}\le \CNJ(X)\bigl(\|u\|^2+\|v\|^2\bigr).
\]
Invariance of Haar measure under the rotation $\zeta\mapsto-\zeta$ gives
\[
 \int_{\T}\|u-\zeta v\|^2\,dm(\zeta)
 =\int_{\T}\|u+\zeta v\|^2\,dm(\zeta).
\]
Integrating the two-sided estimate and using $m(\T)=1$, we obtain
\[
\begin{aligned}
 \frac{\|u\|^2+\|v\|^2}{\CNJ(X)}
 &\le \frac12\int_{\T}
 \bigl(\|u+\zeta v\|^2+\|u-\zeta v\|^2\bigr)\,dm(\zeta)\\
 &=\int_{\T}\|u+\zeta v\|^2\,dm(\zeta)\le \CNJ(X)\bigl(\|u\|^2+\|v\|^2\bigr).
\end{aligned}
\]
Divide by $\|u\|^2+\|v\|^2>0$. Taking the infimum and supremum over $(u,v)\ne(0,0)$, we obtain
\[
 \frac{1}{\CNJ(X)}\le c^\circ_{\mathrm{NJ}}(X)\le C^\circ_{\mathrm{NJ}}(X)\le \CNJ(X).
\]
For the outer inequalities, see \cite[p.~9, Corollary~3.5, Eq.~(3.8)]{Circ}.
For $x,y\in S_X$, the denominator is $\|x\|^2+\|y\|^2=2$. The circular mean lies between the minimum and maximum of the integrand, so
\[
\begin{aligned}
 \max_{\zeta\in\T}\|x+\zeta y\|^2
 &\ge\int_{\T}\|x+\zeta y\|^2\,dm(\zeta)\ge2c^\circ_{\mathrm{NJ}}(X),\\
 \min_{\zeta\in\T}\|x+\zeta y\|^2
 &\le\int_{\T}\|x+\zeta y\|^2\,dm(\zeta)\le2C^\circ_{\mathrm{NJ}}(X).
\end{aligned}
\]
Squaring is continuous and increasing on $[0,\infty)$, so \eqref{eq:def} gives
\[
 \lambda(X)^2=\inf_{x,y\in S_X}\max_{\zeta\in\T}\|x+\zeta y\|^2,\qquad
 \mu(X)^2=\sup_{x,y\in S_X}\min_{\zeta\in\T}\|x+\zeta y\|^2.
\]
Applying these identities to the preceding bounds on the maximum and minimum yields
\begin{equation}\label{eq:circular}
 \lambda(X)^2\ge2c^\circ_{\mathrm{NJ}}(X)\ge2/\CNJ(X),\qquad
 \mu(X)^2\le2C^\circ_{\mathrm{NJ}}(X)\le2\CNJ(X).
\end{equation}
Taking square roots gives \eqref{eq:nj}. In a Hilbert space of complex dimension at least two, the parallelogram identity gives $\CNJ(X)=1$, and $\lambda(X)=\mu(X)=\sqrt2$ as shown above. Hence equality holds throughout \eqref{eq:circular}.

Finally, \eqref{eq:sign} and the identity $J(X)S(X)=2$ proved above give
\[
 \lambda(X)\mu(X)\le\sqrt2\,S(X)J(X)=2\sqrt2.
\]
In complex $\ell_1^2$, the standard basis vectors satisfy $\|e_1+\zeta e_2\|_1=2$ for all $\zeta\in\T$, so $\mu=2$. For $x=(1,1)/2$ and $y=(1,-1)/2$ we have $\|x+y\|_1=\|x-y\|_1=1$. Since $2\le\|x+y\|+\|x-y\|$ for every unit pair, it follows that $S=1$. Corollary~\ref{cor:planes} with $p=1$ and both summands equal to $\mathbb C$ gives $\lambda=\sqrt2$. Hence $\lambda=\sqrt2\,S$ and $\lambda\mu=2\sqrt2$.
\end{proof}

Let $X$ be a complex Banach space with $\dim_{\mathbb C}X\ge2$.
Let $T:E\to F$ be a bounded complex-linear isomorphism of nonzero normed spaces with bounded inverse. For an embedding, we take $F=T(E)$ when computing the distortion, so $T^{-1}$ is defined only on the range. The distortion of $T$ is defined by
\[
 D(T)=\|T\|\,\|T^{-1}\|.
\]
Submultiplicativity of the operator norm gives
\[
 1=\|I_E\|=\|T^{-1}T\|\le \|T^{-1}\|\,\|T\|=D(T).
\]
If $D(T)=1$, then for every $u\in E$ we have
\[
 \|T\|\,\|u\|=\|T^{-1}\|^{-1}\|u\|\le\|Tu\|\le\|T\|\,\|u\|.
\]
Thus $D(T)=1$ if and only if $T$ is a nonzero scalar multiple of a surjective linear isometry.

We define
\[
\begin{aligned}
 d_\infty(X)
 &=\inf_{\substack{E\subseteq X\\ \dim_{\mathbb C} E=2}}
   \ \inf_{T:\,\ell_\infty^2\xrightarrow{\;\cong\;}E}
   \|T\|\,\|T^{-1}\|,\\[4pt]
 d_1(X)
 &=\inf_{\substack{E\subseteq X\\ \dim_{\mathbb C} E=2}}
   \ \inf_{T:\,\ell_1^2\xrightarrow{\;\cong\;}E}
   \|T\|\,\|T^{-1}\|.
\end{aligned}
\]
For $q=1,\infty$, the inner infimum runs over all complex-linear isomorphisms from $\ell_q^2$ onto $E$ and equals the Banach--Mazur distance between $\ell_q^2$ and $E$~\cite[p.~238]{PelczynskiBM}.
The outer infimum runs over all two-dimensional complex subspaces $E$ of $X$. Thus $d_\infty(X)$ and $d_1(X)$ measure how closely such subspaces can approximate $\ell_\infty^2$ and $\ell_1^2$, respectively. In particular, $d_\infty(X)\ge1$ and $d_1(X)\ge1$.

Jarosz established the bounds for $\lambda(X)$ in \cite[p.~297, item~(i)]{Jar} and stated both endpoint criteria on the same page. Our coordinate estimates also yield two-sided bounds for $\mu(X)$.
\begin{proposition}\label{prop:dist}
Let $X$ be a complex Banach space with $\dim_{\C}X\ge2$. Then
\[
 \frac{2d_\infty(X)}{1+d_\infty(X)}\le\lambda(X)\le d_\infty(X),
 \qquad
 \frac2{d_1(X)}\le\mu(X)\le1+\frac1{d_1(X)}.
\]
In particular $\lambda(X)=1$ precisely when $d_\infty(X)=1$, and $\mu(X)=2$ precisely when $d_1(X)=1$. A pair attaining $\lambda(X)=1$ spans an isometric copy of $\ell_\infty^2$, and a pair attaining $\mu(X)=2$ spans an isometric copy of $\ell_1^2$.
\end{proposition}
\begin{proof}
\ProofStep{1}{Comparing $d_\infty(X)$ and $\lambda(X)$.}
Let $E$ be a two-dimensional complex subspace of $X$ and let $T:\ell_\infty^2\to E$ be a complex-linear isomorphism. The inverse $T^{-1}$ is defined on $E$. For the standard basis vectors $e_1,e_2$, set
\[
 a_i=\|Te_i\|_X\quad(i=1,2),\qquad
 x=\frac{Te_1}{a_1},\quad y=\frac{Te_2}{a_2}.
\]
Since $T$ is injective, $a_1,a_2>0$ and $x,y\in S_X$. The estimate $1=\|T^{-1}Te_i\|_\infty\le\|T^{-1}\|a_i$ gives $\frac{1}{a_i}\le\|T^{-1}\|$. For every $\zeta\in\T$,
\[
\begin{aligned}
 \|x+\zeta y\|_X
 &=\left\|T\left(\frac{e_1}{a_1}+\frac{\zeta e_2}{a_2}\right)\right\|_X
 \le\|T\|\left\|\frac{e_1}{a_1}+\frac{\zeta e_2}{a_2}\right\|_\infty\\
 &=\|T\|\max\left\{\frac{1}{a_1},\frac{1}{a_2}\right\}\le\|T\|\,\|T^{-1}\|=D(T).
\end{aligned}
\]
Thus $\lambda(X)\le\max_{\zeta\in\T}\|x+\zeta y\|_X\le D(T)$. Taking the infimum over all such $T$ and their ranges gives $\lambda(X)\le d_\infty(X)$.

Conversely, fix any $x,y\in S_X$ and put $M=\max_{\zeta\in\T}\|x+\zeta y\|_X$. The triangle inequality and $2x=(x+y)+(x-y)$ give $1\le M\le2$. For $\alpha,\beta\in\T$ we have
\[
 \|\alpha x+\beta y\|=\|x+\bar\alpha\beta y\|\le M.
\]
Every point of the closed unit disk is a convex combination of two antipodal points. Decomposing each coordinate in this way and taking products of the coefficients expresses any point of the closed bidisk as a convex combination of at most four points of $\T^2$. Convexity of the norm therefore gives $\|\alpha x+\beta y\|\le M$ whenever $|\alpha|,|\beta|\le1$. For $(a,b)\ne(0,0)$, let $r=\max\{|a|,|b|\}$. Applying this bound to $(a/r,b/r)$ and using homogeneity, we obtain
\[
 \|ax+by\|\le M\max\{|a|,|b|\}.
\]
The estimate also holds for $a=b=0$.

By the Hahn--Banach theorem, choose $f\in X^*$ with $\|f\|=1$ and $f(x)=1$. If $f(y)\ne0$, taking $\zeta=\overline{f(y)}/|f(y)|$ gives $\zeta f(y)=|f(y)|$. If $f(y)=0$, every phase has this property. Together with the triangle inequality, this gives
\[
 1+|f(y)|=\max_{\zeta\in\T}|f(x+\zeta y)|
 \le\max_{\zeta\in\T}\|x+\zeta y\|_X=M.
\]
Hence $|f(y)|\le M-1$. If $|a|\ge|b|$, then
\[
\begin{aligned}
 \|ax+by\|&\ge |a+b f(y)|\ge |a|-|b|\,|f(y)|\\
 &\ge |a|-(M-1)|b|\ge(2-M)|a|.
\end{aligned}
\]
If $|b|\ge|a|$, choose $g\in X^*$ with $\|g\|=1$ and $g(y)=1$. Since $\|y+\zeta x\|_X=\|x+\bar\zeta y\|_X$, the same argument gives $1+|g(x)|\le M$. Thus
\[
 \|ax+by\|\ge |a g(x)+b|\ge |b|-(M-1)|a|\ge(2-M)|b|.
\]
Together these estimates show that the complex-linear map $S:\ell_\infty^2\to X$ given by $S(a,b)=ax+by$ satisfies
\[
 (2-M)\|(a,b)\|_\infty\le\|S(a,b)\|_X\le M\|(a,b)\|_\infty.
\]
If $M<2$, the lower bound implies that $S$ is injective and hence has a two-dimensional range. For $w=S(a,b)$ in this range, we have
\[
 \|S^{-1}w\|_\infty=\|(a,b)\|_\infty\le\frac{\|w\|_X}{2-M}.
\]
Thus $\|S^{-1}\|\le\frac{1}{2-M}$. Combining this with $\|S\|=\sup_{\|(a,b)\|_\infty\le1}\|S(a,b)\|_X\le M$ yields
\[
 d_\infty(X)\le D(S)=\|S\|\,\|S^{-1}\|\le\frac{M}{2-M},
 \qquad 2d_\infty(X)\le M\bigl(1+d_\infty(X)\bigr).
\]
It follows that $M\ge 2d_\infty(X)/(1+d_\infty(X))$. This bound also holds when $M=2$, since the right-hand side is less than $2$. Taking the infimum over all unit pairs yields
\[
 \lambda(X)=\inf_{x,y\in S_X}\max_{\zeta\in\T}\|x+\zeta y\|_X\ge\frac{2d_\infty(X)}{1+d_\infty(X)}.
\]

If $\lambda(X)=1$, then $2d_\infty(X)\le1+d_\infty(X)$, so $d_\infty(X)\le1$. Since $d_\infty(X)\ge1$, we obtain $d_\infty(X)=1$. Conversely, if $d_\infty(X)=1$, then $1\le\lambda(X)\le d_\infty(X)=1$. Neither implication requires the infimum defining $d_\infty(X)$ to be attained. If a unit pair attains $\lambda(X)=1$, then $M=1$ for that pair. The two bounds on $S$ now give $\|S(a,b)\|_X=\max\{|a|,|b|\}$, so $S$ embeds $\ell_\infty^2$ isometrically into $X$.

\smallskip
\indent\ProofStep{2}{Comparing $d_1(X)$ and $\mu(X)$.}
Let $T:\ell_1^2\to E\subseteq X$ be a complex-linear isomorphism onto $E$. As in Step~1, set $a_i=\|Te_i\|_X\ (i=1,2)$, $x=Te_1/a_1$ and $y=Te_2/a_2$. Since $0<a_i\le\|T\|$, for every $\zeta\in\T$ we have
\[
\begin{aligned}
 \|x+\zeta y\|_X
 &\ge\frac{\|T^{-1}(x+\zeta y)\|_1}{\|T^{-1}\|}
 =\frac{1}{\|T^{-1}\|}\left\|\frac{e_1}{a_1}+\frac{\zeta e_2}{a_2}\right\|_1\\
 &=\frac{1}{\|T^{-1}\|}\left(\frac{1}{a_1}+\frac{1}{a_2}\right)
 \ge\frac{2}{\|T\|\,\|T^{-1}\|}=\frac{2}{D(T)}.
\end{aligned}
\]
This bound is uniform in $\zeta$, so $\mu(X)\ge\min_{\zeta\in\T}\|x+\zeta y\|_X\ge\frac{2}{D(T)}$. Given $\varepsilon>0$, choose $T$ with $D(T)<d_1(X)+\varepsilon$. Then $\mu(X)>2/(d_1(X)+\varepsilon)$. Letting $\varepsilon\downarrow0$ yields
\[
 \mu(X)\ge\frac{2}{d_1(X)}.
\]

For the upper bound, fix $x,y\in S_X$ and put $m_0=\min_{\zeta\in\T}\|x+\zeta y\|_X$. If $m_0\le1$, then $m_0\le1+1/d_1(X)$. Suppose that $m_0>1$. For each $\zeta\in\T$, the vector $x+\zeta y$ is nonzero, so the Hahn--Banach theorem gives $f_\zeta\in X^*$ such that
\[
 \|f_\zeta\|=1,\qquad f_\zeta(x+\zeta y)=\|x+\zeta y\|_X\ge m_0.
\]
Taking real parts gives $\RealPart f_\zeta(x)+\RealPart(\zeta f_\zeta(y))\ge m_0$. Since $|f_\zeta(x)|,|f_\zeta(y)|\le1$, each real part is at most one. Consequently,
\[
 \RealPart f_\zeta(x)\ge m_0-1,\qquad
 \RealPart(\zeta f_\zeta(y))\ge m_0-1.
\]

Let $a,b\in\mathbb C$. If $ab\ne0$, write $a=|a|e^{\iu \alpha}$ and $b=|b|e^{\iu \beta}$ and choose
\[
 \zeta=e^{\iu (\beta-\alpha)}
 =\frac{b}{|b|}\,\overline{\left(\frac{a}{|a|}\right)}.
\]
Since $e^{\iu \alpha}\zeta=e^{\iu \beta}$, we have
\[
 ax+by=e^{\iu \alpha}\bigl(|a|x+|b|\zeta y\bigr).
\]
Using $|e^{\iu \alpha}|=1$ and the complex linearity of the corresponding functional $f_\zeta$, we obtain
\[
\begin{aligned}
 \|ax+by\|
 &=\bigl\|\,|a|x+|b|\zeta y\,\bigr\|\\
 &\ge\bigl|\,|a|f_\zeta(x)+|b|\zeta f_\zeta(y)\,\bigr|\\
 &\ge |a|\RealPart f_\zeta(x)+|b|\RealPart(\zeta f_\zeta(y))\\
 &\ge (m_0-1)(|a|+|b|).
\end{aligned}
\]
If $ab=0$, then $\|ax+by\|=|a|+|b|$, and the lower bound still holds because $m_0\le2$. Together with the triangle inequality, this shows that the complex-linear map $U:\ell_1^2\to X$ given by $U(a,b)=ax+by$ satisfies
\[
 (m_0-1)\|(a,b)\|_1\le\|U(a,b)\|_X\le\|(a,b)\|_1.
\]
Since $m_0>1$, the lower bound implies that $U$ is injective. The upper bound gives $\|U\|\le1$. For $w=U(a,b)$, the lower bound also gives
\[
 \|U^{-1}w\|_1=\|(a,b)\|_1\le\frac{\|w\|_X}{m_0-1}.
\]
Thus $U$ is an isomorphism onto its two-dimensional range and $\|U^{-1}\|\le\frac{1}{m_0-1}$. By the definition of $d_1(X)$,
\[
 d_1(X)\le D(U)=\|U\|\,\|U^{-1}\|\le\frac{1}{m_0-1},
 \qquad m_0\le1+\frac{1}{d_1(X)}.
\]
The bound on $m_0$ holds in both cases. Taking the supremum over all unit pairs gives
\[
 \mu(X)=\sup_{x,y\in S_X}\min_{\zeta\in\T}\|x+\zeta y\|_X\le1+\frac{1}{d_1(X)}.
\]

If $d_1(X)=1$, then $2=2/d_1(X)\le\mu(X)\le2$. Conversely, if $\mu(X)=2$, then $2\le1+1/d_1(X)$, so $d_1(X)\le1$. Together with $d_1(X)\ge1$, this gives $d_1(X)=1$. Neither implication requires a unit pair to attain the supremum defining $\mu(X)$. If a unit pair attains $\mu(X)=2$, then $m_0=2$ for that pair. The two bounds on $U$ give $\|U(a,b)\|_X=|a|+|b|$, so $U$ embeds $\ell_1^2$ isometrically into $X$.
\end{proof}

\begin{corollary}\label{cor:dual}
For every $X$ of complex dimension at least two,
\[
 d_1(X^*)\le d_\infty(X),\qquad
 \mu(X^*)\ge\frac{2}{d_\infty(X)}
 \ge\frac{2(2-\lambda(X))}{\lambda(X)}.
\]
In particular $\lambda(X)=1$ forces $\mu(X^*)=2$.
\end{corollary}
\begin{proof}
\addtolength{\abovedisplayskip}{-2pt}
\addtolength{\belowdisplayskip}{-2pt}
\addtolength{\belowdisplayshortskip}{-1pt}
Let $T:\ell_\infty^2\to X$ be a complex-linear embedding, put $E=T(\ell_\infty^2)$, and regard $T^{-1}$ as an operator from $E$ to $\ell_\infty^2$. Let $e_1,e_2$ be the standard basis vectors and $e_1^*,e_2^*$ the coordinate functionals. For $j=1,2$, the complex Hahn--Banach theorem gives a norm-preserving extension $f_j\in X^*$ of $e_j^*\circ T^{-1}$. Thus
\[
 f_j|_E=e_j^*\circ T^{-1},\qquad
 \|f_j\|_{X^*}=\|e_j^*\circ T^{-1}\|_{E^*}\le\|T^{-1}\|.
\]
Define $R:X\to\ell_\infty^2$ by $Rx=(f_1(x),f_2(x))$. For every $u\in\ell_\infty^2$ we have $R(Tu)=(e_1^*(u),e_2^*(u))=u$. Hence $R\circ T=I_{\ell_\infty^2}$ and $R|_E=T^{-1}$. By the definition of the supremum norm,
\[
 \|T^{-1}\|=\bigl\|R|_E\bigr\|\le\|R\|
 =\max\{\|f_1\|_{X^*},\|f_2\|_{X^*}\}\le\|T^{-1}\|.
\]
In particular, $\|R\|=\|T^{-1}\|$. Taking adjoints gives
\[
 R^*:(\ell_\infty^2)^*\to X^*,\qquad
 T^*\circ R^*=(R\circ T)^*=I_{(\ell_\infty^2)^*}.
\]
Thus $R^*$ is injective. Writing $F=R^*((\ell_\infty^2)^*)\subseteq X^*$, we have
\[
 (R^*)^{-1}=T^*|_F:F\to(\ell_\infty^2)^*.
\]

Consider the complex-linear map $J:(\ell_\infty^2)^*\to\ell_1^2$ given by $J\varphi=(\varphi(e_1),\varphi(e_2))$. It is onto because a linear functional can take arbitrary prescribed values on the two basis vectors. The triangle inequality gives the upper bound below, and choosing the phases of $u_1,u_2$ so that both summands are nonnegative real numbers gives equality. Thus
\[
 \|\varphi\|_{(\ell_\infty^2)^*}=\sup_{\max\{|u_1|,|u_2|\}\le1}
 |u_1\varphi(e_1)+u_2\varphi(e_2)|
 =|\varphi(e_1)|+|\varphi(e_2)|=\|J\varphi\|_1.
\]
Hence $J$ is an isometric isomorphism with $\|J\|=\|J^{-1}\|=1$. Set
\[
 \widetilde T=R^*\circ J^{-1}:\ell_1^2\to X^*,\qquad \widetilde T(\ell_1^2)=F.
\]
Then $\widetilde T$ is an isomorphism onto the two-dimensional complex subspace $F$, and
\[
 (\widetilde T)^{-1}=J\circ(R^*)^{-1}=J\circ(T^*|_F):F\to\ell_1^2.
\]
An operator and its adjoint have the same norm, so
\[
 \begin{aligned}
 \|\widetilde T\|&\le\|R^*\|\,\|J^{-1}\|=\|R\|=\|T^{-1}\|,\\
 \|(\widetilde T)^{-1}\|&\le\|J\|\,\bigl\|T^*|_F\bigr\|\le\|J\|\,\|T^*\|=\|T\|.
 \end{aligned}
\]
It follows that
\[
 d_1(X^*)\le D(\widetilde T)
 =\|\widetilde T\|\,\|(\widetilde T)^{-1}\|
 \le\|T^{-1}\|\,\|T\|=D(T).
\]
Taking the infimum over all such embeddings $T$ yields
\[
 d_1(X^*)\le\inf_T D(T)=d_\infty(X).
\]

Since $X^*$ contains $F$, Proposition~\ref{prop:dist} applies to $X^*$. Both distortion parameters are at least one, so
\[
 \mu(X^*)\ge\frac{2}{d_1(X^*)}\ge\frac{2}{d_\infty(X)}.
\]
Applying Proposition~\ref{prop:dist} to $X$ gives
\[
 (1+d_\infty(X))\lambda(X)\ge2d_\infty(X),
 \qquad
 \lambda(X)\ge d_\infty(X)(2-\lambda(X)).
\]
Since $d_\infty(X)\ge1$ and $\lambda(X)\ge1$, multiplying the second inequality by $2/(d_\infty(X)\lambda(X))$ gives
\[
 \frac{2}{d_\infty(X)}\ge\frac{2(2-\lambda(X))}{\lambda(X)}.
\]
This also covers $\lambda(X)=2$, since we have not divided by $2-\lambda(X)$. Finally, if $\lambda(X)=1$, then Proposition~\ref{prop:dist} gives $d_\infty(X)=1$, whence $\mu(X^*)\ge 2/d_\infty(X)=2$. The triangle inequality gives $\mu(X^*)\le2$, so $\mu(X^*)=2$.
\end{proof}
\section{Exact values at the endpoints}

\begin{theorem}\label{th:ends}
Let $n\ge2$ and let $H_1,\ldots,H_n$ be nonzero complex Hilbert spaces. Then
\[
\begin{array}{c|cc}
 &\lambda&\mu\\ \hline
 X_{1,n} & \displaystyle\frac{2}{n\sin(\pi/(2n))} &2\\[4pt]
 X_{\infty,n} &1& \displaystyle 2\cos(\pi/(2n)).
\end{array}
\]
In particular, the assertion about replacement of scalar coordinates in Theorem~\ref{th:blocks} holds also for $p=\infty$.
\end{theorem}
\begin{proof}
\addtolength{\abovedisplayskip}{-2pt}
\addtolength{\belowdisplayskip}{-2pt}
\addtolength{\belowdisplayshortskip}{-1pt}
\ProofCase{1}{The $\ell_1$-sum.}
Taking $p=1$ in \eqref{eq:low} of Theorem~\ref{th:blocks} gives
\[
 \mu(X_{1,n})=2,\qquad
 \lambda(X_{1,n})=\min_{\nu\in\PP_n}\max_{0\le\theta\le2\pi} P_\nu(\theta).
\]
Fix $\nu\in\PP_n$ and write $\nu=\sum_{j=1}^r w_j\delta_{e^{\iu\phi_j}}$, where $1\le r\le n$, the atoms are distinct, $w_j>0$, and $\sum_{j=1}^r w_j=1$. The chord length formula gives
\[
 P_\nu(\theta)=\sum_{j=1}^r w_j|1-e^{\iu(\theta-\phi_j)}|
 =2\sum_{j=1}^r w_j\left|\sin\frac{\theta-\phi_j}{2}\right|.
\]
Regard $\C$ as the Euclidean plane with inner product $u\cdot v=\RealPart(u\bar v)$. For $u=e^{\iu\theta/2}$ and $v_j=\iu e^{\iu\phi_j/2}$ we have
\[
 u\cdot v_j=\RealPart\bigl(-\iu e^{\iu(\theta-\phi_j)/2}\bigr)
 =\sin\frac{\theta-\phi_j}{2}.
\]
Let $Z$ be the Minkowski sum of the segments $[-w_jv_j,w_jv_j]$ centered at the origin. Thus
\[
 Z=\sum_{j=1}^r[-w_jv_j,w_jv_j]
   =\left\{\sum_{j=1}^r t_jv_j:-w_j\le t_j\le w_j\ (1\le j\le r)\right\}.
\]
For each unit direction $u$, we can maximize the terms $t_j(u\cdot v_j)$ independently. If $u\cdot v_j\ne0$, we choose the endpoint $t_j=\pm w_j$ with the same sign as $u\cdot v_j$. If $u\cdot v_j=0$, every $t_j$ in the interval is admissible. Thus the support function of $Z$ satisfies
\begin{equation}\label{eq:support}
 h_Z(u)=\max_{v\in Z}u\cdot v=\sum_{j=1}^r w_j|u\cdot v_j|,
 \qquad P_\nu(\theta)=2h_Z(e^{\iu \theta/2}).
\end{equation}
As $\theta$ ranges over $[0,2\pi]$, the point $e^{\iu\theta/2}$ traces a semicircle. Since $Z=-Z$, we have $h_Z(-u)=h_Z(u)$, so the maximum over this semicircle equals that over the full circle. Put $R=\max_{v\in Z}|v|$. By compactness and the identity $\max_{|u|=1}u\cdot v=|v|$,
\[
 \max_{0\le\theta\le2\pi} P_\nu(\theta)=2\max_{|u|=1}h_Z(u)
 =2\max_{v\in Z}\max_{|u|=1}u\cdot v=2R.
\]
The disk of radius $R$ centered at the origin contains $Z$. If $v\in Z$ and $|v|=R$, then $-v\in Z$ as well, so every disk containing $Z$ has diameter at least $2R$.

\indent\pagebreak[3]\ProofSubheading{Perimeter of $Z$.}
In the Minkowski sum $Z=\sum_{j=1}^r[-w_jv_j,w_jv_j]$, combine the parallel segments. For each line $L$ spanned by a generator, put
\[
 W_L=\sum_{j:\,v_j\in L}w_j.
\]
The combined segment along $L$ has length $2W_L$. By \eqref{eq:support}, if $u\perp L$, this entire segment contributes to the supporting face, while each other group contributes a fixed endpoint. If $u$ is perpendicular to none of the generating lines, the support point is unique. Each group thus gives exactly two opposite edges of length $2W_L$. If $Z$ is a segment, we count its length twice. Hence
\[
 \operatorname{per}(Z)=\sum_L 2(2W_L)
 =4\sum_{j=1}^r w_j=4.
\]

\indent\ProofSubheading{Bound on the circumradius $R$.}
There are at most $n$ generating directions, so the number $d$ of vertices of $Z$ is at most $2n$. Suppose first that $d\ge3$. Let $Q$ be the convex hull of the radial projections $Rv/|v|$ of the vertices $v$ of $Z$. Since $Z$ is centrally symmetric and has nonempty interior, the origin is an interior point. Distinct vertices therefore lie on distinct rays from the origin. The projected vertices occur in antipodal pairs, so $0\in Q$. Each original vertex lies on the segment from $0$ to its projection. Hence $Z\subseteq Q$, and $Q$ is an inscribed $d$-gon. Intersecting $Q$ successively with the closed supporting half-planes of the edges of $Z$ yields $Z$. Each nontrivial cut replaces a boundary chain by its chord, so $\operatorname{per}(Z)\le\operatorname{per}(Q)$.

Let $2\alpha_1,\ldots,2\alpha_d$ be the successive central angles of $Q$, so that $\sum_{\ell=1}^d\alpha_\ell=\pi$. The chord length formula and the concavity of sine on $[0,\pi]$ give
\[
 \operatorname{per}(Z)\le 2R\sum_{\ell=1}^d\sin\alpha_\ell
 \le 2dR\sin\frac{\pi}{d}.
\]
If $Z$ is a segment, then $d=2$ and $\operatorname{per}(Z)=4R=2dR\sin(\pi/d)$. For $s\ge2$, put $t=\pi/s$. Then
\[
 \frac{d}{ds}\bigl(s\sin(\pi/s)\bigr)
 =\sin t-t\cos t=\int_0^t u\sin u\,du>0.
\]
Since $d\le2n$, we obtain
\[
 \operatorname{per}(Z)\le 4nR\sin\frac{\pi}{2n}.
\]
Substituting $\operatorname{per}(Z)=4$ yields
\[
 4\le 4nR\sin\frac{\pi}{2n}
 \quad\Longrightarrow\quad
 R\ge\frac{1}{n\sin(\pi/(2n))}.
\]
Consequently, for every $\nu\in\PP_n$,
\[
 \max_{0\le\theta\le2\pi} P_\nu(\theta)
 =2R\ge\frac{2}{n\sin(\pi/(2n))}.
\]

Take $r=n$, $w_j=1/n$, and $\phi_j=2\pi j/n$ for $1\le j\le n$. The $n$ generating lines now have equally spaced directions modulo $\pi$, with spacing $\pi/n$. Hence all $2n$ edges of $Z$ have length $2/n$, and successive outward normals turn through $\pi/n$. Thus $Z$ is a regular $2n$-gon centered at the origin. The side length formula gives
\[
 2R\sin\frac{\pi}{2n}=\frac{2}{n},\qquad R=\frac{1}{n\sin(\pi/(2n))}.
\]
Thus the lower bound is attained, and
\[
 \lambda(X_{1,n})=\min_{\nu\in\PP_n}\max_{0\le\theta\le2\pi} P_\nu(\theta)
 =\frac{2}{n\sin(\pi/(2n))}.
\]

\indent\ProofCase{2}{The $\ell_\infty$-sum.}
In $X_{\infty,n}=(H_1\oplus\cdots\oplus H_n)_\infty$, choose unit vectors $x,y$ supported on the first and second summands, respectively. Then $\|x+\zeta y\|_\infty=1$ for every $\zeta\in\T$, so $\lambda(X_{\infty,n})\le1$. Conversely, for any unit pair, the identity $2x=(x+y)+(x-y)$ gives
\[
 2\le\|x+y\|_\infty+\|x-y\|_\infty
 \le2\max_{\zeta\in\T}\|x+\zeta y\|_\infty.
\]
Taking the infimum over all unit pairs yields $\lambda(X_{\infty,n})=1$.

To estimate $\mu(X_{\infty,n})$, fix $x=(x_j)_{j=1}^n,y=(y_j)_{j=1}^n\in S_{X_{\infty,n}}$. Set $a_j=\|x_j\|_{H_j}$, $b_j=\|y_j\|_{H_j}$, and $q_j=\langle x_j,y_j\rangle_{H_j}$. Then $a_j,b_j\le1$ and $|q_j|\le a_jb_j\le1$ by the Cauchy--Schwarz inequality. Take $\phi_j=\arg q_j$ if $q_j\ne0$ and choose $\phi_j$ arbitrarily otherwise. Since the inner product is linear in its first variable,
\[
 \begin{aligned}
 \|x_j+e^{\iu\theta}y_j\|_{H_j}^2
 &=a_j^2+b_j^2+2\RealPart(e^{-\iu\theta}q_j)\\
 &=a_j^2+b_j^2+2|q_j|\cos(\theta-\phi_j).
 \end{aligned}
\]
Write $\delta(\theta,\phi)=\min_{k\in\mathbb Z}|\theta-\phi+2k\pi|\in[0,\pi]$ for angular distance. Mark the distinct points $e^{\iu\phi_j}$ for which $q_j\ne0$. If there are $r$ marked points with $1\le r\le n$, the $r$ successive gaps have total length $2\pi$, with the whole circle counted as one gap when $r=1$. Let $e^{\iu\theta_0}$ be the midpoint of a longest gap. In either direction one must traverse at least half of this gap to reach any marked point. Hence for every $j$ with $q_j\ne0$,
\[
 \delta(\theta_0,\phi_j)\ge\frac{\pi}{r}\ge\frac{\pi}{n},
 \qquad
 \cos(\theta_0-\phi_j)=\cos\delta(\theta_0,\phi_j)
 \le\cos\frac{\pi}{n}.
\]
If all $q_j$ vanish, choose $\theta_0$ arbitrarily. Since $n\ge2$, we have $\cos(\pi/n)\ge0$. Thus for every $j$, including those with $q_j=0$,
\[
 \|x_j+e^{\iu\theta_0}y_j\|_{H_j}^2
 \le a_j^2+b_j^2+2|q_j|\cos\frac{\pi}{n}
 \le 2+2\cos\frac{\pi}{n}.
\]
The same angle $\theta_0$ works for every summand. Consequently,
\[
 \begin{aligned}
 \min_{\zeta\in\T}\|x+\zeta y\|_\infty&
 \le\|x+e^{\iu\theta_0}y\|_\infty=\max_{1\le j\le n}\|x_j+e^{\iu\theta_0}y_j\|_{H_j}
 \\ & \le\sqrt{2+2\cos(\pi/n)}=2\cos\frac{\pi}{2n}.
 \end{aligned}
\]
Taking the supremum over all unit pairs gives
\[
 \mu(X_{\infty,n})=\sup_{x,y\in S_{X_{\infty,n}}}\min_{\zeta\in\T}\|x+\zeta y\|_\infty\le2\cos\frac{\pi}{2n}.
\]

To attain this bound, choose a unit vector $e_j$ in each $H_j$ and set
\[
 x_j=e_j,\qquad y_j=e^{2\pi \iu j/n}e_j,\qquad 1\le j\le n.
\]
Then $\|x\|_\infty=\|y\|_\infty=1$ and $q_j=\langle e_j,e^{2\pi \iu j/n}e_j\rangle_{H_j}=e^{-2\pi \iu j/n}$, so $\phi_j\equiv-2\pi j/n\pmod{2\pi}$. These phases are equally spaced. Put $\Delta(\theta)=\min_{1\le j\le n}\delta(\theta,\phi_j)$. Each gap has length $2\pi/n$, so $\Delta(\theta)\le\pi/n$, with equality at every gap midpoint. Since cosine decreases on $[0,\pi]$,
\[
 \|x+e^{\iu\theta}y\|_\infty^2
 =\max_{1\le j\le n}\bigl(2+2\cos(\theta-\phi_j)\bigr)
 =2+2\cos\Delta(\theta).
\]
At the midpoint $\theta_*$ of any gap, $\Delta(\theta_*)=\pi/n$. Hence
\[
 \min_{\zeta\in\T}\|x+\zeta y\|_\infty
 =\|x+e^{\iu\theta_*}y\|_\infty =\sqrt{2+2\cos(\pi/n)}=2\cos\frac{\pi}{2n}.
\]
Thus $\mu(X_{\infty,n})\ge2\cos(\pi/(2n))$. Combining the two bounds gives $\mu(X_{\infty,n})=2\cos(\pi/(2n))$. Both constructions for the supremum norm require at most one unit vector in each summand. Thus replacing the scalar coordinates by arbitrary nonzero complex Hilbert spaces leaves both constants unchanged.
\end{proof}

\begin{remark}\label{rem:comparison-duality}
\textup{(i)}\enspace \emph{Comparison with classical geometric constants.}
For $n\ge2$ and $X\in\{X_{1,n},X_{\infty,n}\}$, we have
\[
 \bigl(J(X),S(X),\CNJ(X)\bigr)=(2,1,2).
\]
Indeed, choosing a unit vector in each of the first two summands gives isometric copies of $\ell_1^2$ and $\ell_\infty^2$, respectively. Take $x=(1,0)$ and $y=(0,1)$ in $\ell_1^2$, and $x=(1,1)$ and $y=(1,-1)$ in $\ell_\infty^2$. Both unit pairs satisfy $\|x+y\|=\|x-y\|=2$, so $J(X)$ and $\CNJ(X)$ attain their common upper bound of $2$. The identity $J(X)S(X)=2$ then gives $S(X)=1$.

Put $t_n=\pi/(2n)$. By Theorem~\ref{th:ends}, as $n\to\infty$,
\[
 \lambda(X_{1,n})=\frac{2}{n\sin t_n}=\frac4\pi\,\frac{t_n}{\sin t_n}\searrow\frac4\pi,
 \qquad
 \mu(X_{\infty,n})=2\cos t_n\nearrow2.
\]
Since $t_n\searrow0$ and both $\sin t/t$ and $\cos t$ decrease strictly on $(0,\pi/2)$, the first sequence decreases strictly and the second increases strictly. Thus the triple $(J,S,\CNJ)$ determines neither $\lambda$ nor $\mu$. In particular, taking $n=2$ with complex scalar summands gives
\[
 \lambda(\ell_1^2)\mu(\ell_1^2)=2\sqrt2,\qquad
 \lambda(\ell_\infty^2)\mu(\ell_\infty^2)=\sqrt2.
\]

\smallskip\noindent \textup{(ii)}\enspace \emph{Products under duality.}
Let $n\ge2$, $1\le p\le\infty$, and $1/p+1/p'=1$, with $1/\infty=0$. The dual of a finite direct sum admits the isometric identification
\[
 X_{p,n}^*\cong (H_1^*\oplus\cdots\oplus H_n^*)_{p'}.
\]
If $2\le p\le\infty$, then $1\le p'\le2$. Since each $H_j^*$ is again a nonzero complex Hilbert space, Theorems~\ref{th:blocks} and~\ref{th:ends} give
\[
 \lambda(X_{p,n})\mu(X_{p,n}^*)
 =2^{1/p}\cdot 2^{1/p'}=2^{1/p+1/p'}=2.
\]
For $p=1$ we have $p'=\infty$. Setting $t_n=\pi/(2n)$ in Theorem~\ref{th:ends}, we obtain
\[
 \lambda(X_{1,n})\mu(X_{1,n}^*)
 =\frac{2}{n\sin t_n}\cdot 2\cos t_n
 =\frac4n\cot\frac{\pi}{2n}
 =\frac8\pi\,t_n\cot t_n.
\]
Since
\[
 \frac{d}{dt}(t\cot t)=\frac{\sin 2t-2t}{2\sin^2 t}<0
 \qquad (0<t<\pi/2),
\]
and $t_n\searrow0$, the product increases strictly with $n$. It equals $2$ for $n=2$ and exceeds $2$ for every $n>2$. As $\lim_{t\to0^+}t\cot t=1$, we conclude that
\[
 \lim_{n\to\infty}\lambda(X_{1,n})\mu(X_{1,n}^*)=\frac8\pi.
\]
\end{remark}

\begin{corollary}\label{cor:embedding}
For $n\ge2$, the least distortions of complex-linear embeddings of $\ell_1^2$ into $X_{\infty,n}$ and of $\ell_\infty^2$ into $X_{1,n}$ are given by
\[
 d_1(X_{\infty,n})=\sec\frac{\pi}{2n},\qquad
 d_\infty(X_{1,n})=\frac{2}{n\sin(\pi/(2n))}.
\]
Both infima are attained by embeddings whose $j$th coordinates lie in a fixed line in $H_j$ for each $j$.
\end{corollary}
\begin{proof}
\addtolength{\abovedisplayskip}{-2pt}
\addtolength{\belowdisplayskip}{-2pt}
\addtolength{\belowdisplayshortskip}{-1pt}
Let $\omega=e^{2\pi \iu/n}$ and fix $e_j\in S_{H_j}$ for each $1\le j\le n$. We take the inverse of each embedding on its range.

\indent\ProofStep{1}{Embedding $\ell_1^2$ into $X_{\infty,n}$.}
Proposition~\ref{prop:dist} gives $\mu(X_{\infty,n})\ge 2/d_1(X_{\infty,n})$. Rearranging and applying Theorem~\ref{th:ends}, we obtain
\[
 d_1(X_{\infty,n})\ge\frac{2}{\mu(X_{\infty,n})}
 =\frac{2}{2\cos(\pi/(2n))}=\sec\frac{\pi}{2n}.
\]
To attain this bound, define the complex-linear map
\[
 T:\ell_1^2\longrightarrow X_{\infty,n},\qquad
 T(a,b)=\bigl((a+\omega^j b)e_j\bigr)_{j=1}^n.
\]
For all $a,b\in\C$, the triangle inequality gives
\[
 \|T(a,b)\|_{X_{\infty,n}}
 =\max_{1\le j\le n}|a+\omega^j b|
 \le |a|+|b|=\|(a,b)\|_{\ell_1^2}.
\]
Equality at $(a,b)=(1,0)$ gives $\|T\|=1$.

If $ab\ne0$, the arguments of the numbers $\omega^j b$ are equally spaced around the circle, with consecutive gaps of $2\pi/n$. Choose $j$ so that the angle $\delta$ between $a$ and $\omega^j b$ is at most $\pi/n$. Let $\eta\in\T$ point along the internal angle bisector, taking the common direction when $\delta=0$. Projecting the sum onto this direction gives
\[
 \begin{aligned}
 |a+\omega^j b|
 &\ge \RealPart\bigl(\bar{\eta}(a+\omega^j b)\bigr)\\
 &=(|a|+|b|)\cos\frac{\delta}{2}
 \ge (|a|+|b|)\cos\frac{\pi}{2n}.
 \end{aligned}
\]
If $ab=0$, then $|a+\omega^j b|=|a|+|b|$ for every $j$. In either case,
\[
 \cos\frac{\pi}{2n}\,\|(a,b)\|_{\ell_1^2}
 \le \|T(a,b)\|_{X_{\infty,n}}\le\|(a,b)\|_{\ell_1^2}.
\]
Since $n\ge2$, the coefficient on the left is positive, so $T$ is injective. For $y=T(a,b)$ we have
\[
 \|T^{-1}y\|_{\ell_1^2}=\|(a,b)\|_{\ell_1^2}
 \le\sec\frac{\pi}{2n}\,\|y\|_{X_{\infty,n}}.
\]
Thus $\|T^{-1}\|\le\sec(\pi/(2n))$. Combining this estimate with the lower bound gives
\[
 \sec\frac{\pi}{2n}\le d_1(X_{\infty,n})
 \le D(T)=\|T\|\,\|T^{-1}\|\le\sec\frac{\pi}{2n}.
\]

\indent\ProofStep{2}{Embedding $\ell_\infty^2$ into $X_{1,n}$.}
Proposition~\ref{prop:dist} and Theorem~\ref{th:ends} now yield
\[
 d_\infty(X_{1,n})\ge\lambda(X_{1,n})
 =\frac{2}{n\sin(\pi/(2n))}.
\]
With the same $\omega$ and $e_j$, define the complex-linear map
\[
 U:\ell_\infty^2\longrightarrow X_{1,n},\qquad
 U(a,b)=\frac1n\bigl((a+\omega^j b)e_j\bigr)_{j=1}^n.
\]
By the definition of the $\ell_1$-sum norm,
\[
 \|U(a,b)\|_{X_{1,n}}=\frac1n\sum_{j=1}^n |a+\omega^j b|.
\]
By homogeneity, it suffices to maximize $\|U(a,b)\|_{X_{1,n}}$ over the unit sphere $\|(a,b)\|_{\ell_\infty^2}=\max\{|a|,|b|\}=1$. Convexity allows us to restrict the maximum further to $|a|=|b|=1$. Indeed, each point of the closed unit disk is a convex combination of two points on the circle. Applying convexity first in $a$ with $b$ fixed and then in $b$ with $a$ fixed gives
\[
 \|U\|=\max_{|a|,|b|\le1}\|U(a,b)\|_{X_{1,n}}
 =\max_{|a|=|b|=1}\|U(a,b)\|_{X_{1,n}}.
\]
On this torus, set $\beta=b/a$. Then $|\beta|=1$ and $a+\omega^j b=a(1+\omega^j\beta)$. As $a$ and $b$ vary, $\beta$ ranges over $\T$. Write $e^{\iu\theta}=-\beta$ and put $\nu_n=n^{-1}\sum_{j=1}^n\delta_{\omega^j}$. Complex conjugation permutes the $n$th roots of unity, so for $p=1$ we obtain
\[
 \|U(a,b)\|_{X_{1,n}}
 =\frac1n\sum_{j=1}^n|1+\omega^j\beta|
 =\frac1n\sum_{j=1}^n|1-e^{\iu\theta}\overline{\omega^j}|
 =P_{\nu_n}(\theta).
\]
The equally weighted regular $n$-gon attains the lower bound in the proof of Theorem~\ref{th:ends}. Hence
\[
 \|U\|=\max_{0\le\theta\le2\pi}P_{\nu_n}(\theta)
 =\lambda(X_{1,n})=\frac{2}{n\sin(\pi/(2n))}.
\]

On the other hand, $\sum_{j=1}^n\omega^j=\sum_{j=1}^n\overline{\omega^j}=0$ because $n\ge2$. For arbitrary $a,b\in\C$, averaging gives
\[
 a=\frac1n\sum_{j=1}^n(a+\omega^j b),\qquad
 b=\frac1n\sum_{j=1}^n\overline{\omega^j}(a+\omega^j b).
\]
Applying the triangle inequality to each average yields
\[
 \|(a,b)\|_{\ell_\infty^2}=\max\{|a|,|b|\}
 \le\frac1n\sum_{j=1}^n|a+\omega^j b|=\|U(a,b)\|_{X_{1,n}}.
\]
Thus $U$ is injective. For $y=U(a,b)$ we have
\[
 \|U^{-1}y\|_{\ell_\infty^2}=\|(a,b)\|_{\ell_\infty^2}\le\|y\|_{X_{1,n}}.
\]
Hence $\|U^{-1}\|\le1$, and we conclude that
\[
 \frac{2}{n\sin(\pi/(2n))}\le d_\infty(X_{1,n})
 \le D(U)=\|U\|\,\|U^{-1}\|\le\frac{2}{n\sin(\pi/(2n))}.
\]
Both chains have equal endpoints. Thus
\[
 d_1(X_{\infty,n})=D(T)=\sec\frac{\pi}{2n},\qquad d_\infty(X_{1,n})=D(U)=\frac{2}{n\sin(\pi/(2n))}.
\]
In particular, $T$ and $U$ attain the respective infima. The $j$th coordinate of each map lies in the fixed complex line $\C e_j\subseteq H_j$.
\end{proof}

For example, with $\omega=e^{2\pi\iu/n}$, let
\[
 V_n=\{(a+\omega^j b)_{j=1}^n:a,b\in\C\}\subseteq\ell_\infty^n .
\]
The two columns of $T$ in the scalar case have phase minimum $2\cos(\pi/(2n))$ by the construction in Theorem~\ref{th:ends}. The inclusion $V_n\subseteq\ell_\infty^n$ gives the reverse bound. Thus $\mu(V_n)=2\cos(\pi/(2n))$, yielding infinitely many distinct values in complex dimension two. The Banach--Mazur distance from $\ell_1^2$ to $V_n$ is at least $d_1(\ell_\infty^n)$ and at most $D(T)$. Both bounds equal $\sec(\pi/(2n))$ by Corollary~\ref{cor:embedding}.
\section{Attainment in spaces of continuous functions}

A compact Hausdorff space $K$ is \emph{scattered} if every nonempty closed subset has an isolated point. The distinction between scattered and non-scattered compacta is classical in the geometry of $C(K)$. A compact Hausdorff space $K$ is scattered if and only if every continuous image of $K$ in a Hausdorff space is scattered. An equivalent condition is that no continuous map from $K$ onto $[0,1]$ exists~\cite[p.~214, Main Theorem, conditions~(0), (1), and~(3)]{PS}. For a strictly convex range space $E$, this distinction determines whether a unit pair in $C(K;E)$ attains $\mu=2$. We use strict convexity in the usual sense that the midpoint of any two distinct unit vectors has norm strictly less than one.

\begin{theorem}\label{th:ck}
Let $K$ be an infinite compact Hausdorff space and let $E$ be a nonzero complex Banach space. Then
\[
 \lambda(C(K;E))=1,\qquad \mu(C(K;E))=2 .
\]
The first value is attained. If $E$ is strictly convex, the second value is attained if and only if $K$ is non-scattered.
\end{theorem}
\begin{proof}
\addtolength{\abovedisplayskip}{-2pt}
\addtolength{\belowdisplayskip}{-2pt}
\addtolength{\belowdisplayshortskip}{-1pt}
\ProofStep{1}{The two constants and attainment of $\lambda$.}
Write $X=C(K;E)$ with the supremum norm. Fix an integer $n\ge2$. Since $K$ is infinite, choose distinct points $t_1,\ldots,t_n\in K$. Separate each pair by disjoint open neighborhoods and, for each point, intersect the finitely many neighborhoods so obtained. This gives pairwise disjoint open sets $U_j\ni t_j$.

The compact Hausdorff space $K$ is normal~\cite[p.~129, Proposition~4.25]{FollandRA}. Choose open sets $V_j$ with $t_j\in V_j\subseteq\overline{V_j}\subseteq U_j$. Applying Urysohn's lemma~\cite[p.~122, Lemma~4.15]{FollandRA} to the disjoint closed sets $\{t_j\}$ and $K\setminus V_j$ gives continuous functions $f_j:K\to[0,1]$ such that
\[
 f_j(t_j)=1,\qquad f_j|_{K\setminus V_j}=0,\qquad
 \operatorname{supp}f_j\subseteq\overline{V_j}\subseteq U_j.
\]
Fix $e\in S_E$ and set $F_j(t)=f_j(t)e$. Since $f_j(t_j)=1$ and $0\le f_j\le1$, we have $\|F_j\|_\infty=1$, and at most one $F_j(t)$ is nonzero at any $t\in K$. Hence, for all $a_1,\ldots,a_n\in\C$,
\[
 \left\|\sum_{j=1}^n a_jF_j\right\|_\infty
 =\max_{t\in K}\left\|\sum_{j=1}^n a_j f_j(t)e\right\|_E
 =\max_{1\le j\le n}|a_j|.
\]
Evaluation at the points $t_j$ gives the lower bound in the last equality. Thus $F_1,\ldots,F_n$ span an isometric copy of $\ell_\infty^n$. In particular, for every $\zeta\in\T$,
\[
 \|F_1+\zeta F_2\|_\infty=\max_{t\in K}\|F_1(t)+\zeta F_2(t)\|_E=\max\{1,|\zeta|\}=1.
\]
Hence $\lambda(X)\le1$. For the reverse inequality, take any $F,G\in S_X$. Then
\[
 2=\|2F\|_\infty\le\|F+G\|_\infty+\|F-G\|_\infty
 \le 2\max_{\zeta\in\T}\|F+\zeta G\|_\infty.
\]
It follows that $\lambda(X)=1$, attained by $(F_1,F_2)$.

Restricting the supremum in the definition of $\mu(X)$ to unit pairs in this copy and applying Theorem~\ref{th:ends}, we obtain
\[
 \mu(X)\ge\mu(\ell_\infty^n)=2\cos\frac{\pi}{2n}
 \qquad(n\ge2).
\]
Letting $n\to\infty$ gives $\mu(X)\ge2$. The triangle inequality gives $\|F+\zeta G\|_\infty\le2$ for all $F,G\in S_X$ and $\zeta\in\T$, so $\mu(X)=2$.

\indent\ProofStep{2}{Necessity for attainment of $\mu=2$.}
Suppose that $E$ is strictly convex and that $F,G\in S_X$ satisfy
\[
 \min_{\zeta\in\T}\|F+\zeta G\|_\infty=2.
\]
By the upper bound just proved,
\[
 \|F+\zeta G\|_\infty=\max_{s\in K}\|F(s)+\zeta G(s)\|_E=2\qquad(\zeta\in\T).
\]
Fix $\zeta\in\T$. By continuity and compactness of $K$, there is a point $t\in K$, possibly depending on $\zeta$, such that
\[
 2=\|F(t)+\zeta G(t)\|_E
 \le\|F(t)\|_E+\|G(t)\|_E\le2.
\]
Both norms are at most $1$, so $\|F(t)\|_E=\|G(t)\|_E=1$. Moreover,
\[
 \left\|\frac{F(t)+\zeta G(t)}{2}\right\|_E=\frac12\|F(t)+\zeta G(t)\|_E=1.
\]
Strict convexity of $E$ therefore implies $F(t)=\zeta G(t)$. Set
\[
 \mathcal G=\{(t,\zeta)\in K\times\T:
     \|G(t)\|_E=1,\ F(t)=\zeta G(t)\}.
\]
By continuity, $\mathcal G$ is closed in $K\times\T$ and hence compact. On $\mathcal G$ define the coordinate projections
\[
 \pi_K(t,\zeta)=t,\qquad\pi_{\T}(t,\zeta)=\zeta.
\]
We have proved that $\pi_{\T}(\mathcal G)=\T$. The set $L=\pi_K(\mathcal G)$ is compact and hence closed in $K$. For each $t\in L$, the phase satisfying $F(t)=\zeta G(t)$ is unique because $G(t)\ne0$. Thus $\pi_K:\mathcal G\to L$ is a continuous bijection from a compact space to a Hausdorff space and is therefore a homeomorphism~\cite[p.~129, Proposition~4.28]{FollandRA}. Consequently,
\[
 \varphi=\pi_{\T}\circ\pi_K^{-1}:L\longrightarrow\T
\]
is a continuous surjection.

Order the closed subsets $A$ of $L$ satisfying $\varphi(A)=\T$ by reverse inclusion. This family contains $L$. For any nonempty chain $\mathcal A$ in the family and any $z\in\T$, the compact sets
\[
 \bigl\{A\cap\varphi^{-1}(\{z\}):A\in\mathcal A\bigr\}
\]
are nonempty and have the finite intersection property because the chain is totally ordered. Compactness gives a nonempty intersection. Thus $\bigcap_{A\in\mathcal A}A$ still maps onto $\T$ and is an upper bound for the chain. By Zorn's lemma~\cite[p.~5, Lemma~0.2]{FollandRA} there is an inclusion-minimal closed subset $M\subseteq L$ with $\varphi(M)=\T$.

If $t_0$ were isolated in $M$, then $M'=M\setminus\{t_0\}$ would be a proper closed subset of $M$, so $\varphi(M')$ would be compact and closed. For each $z\in\T\setminus\{\varphi(t_0)\}$, choose $t\in M$ with $\varphi(t)=z$. Then $t\ne t_0$, so $t\in M'$. By minimality of $M$ we have $\varphi(M')\ne\T$, and hence
\[
 \T\setminus\{\varphi(t_0)\}\subseteq\varphi(M')\subsetneq\T,
 \qquad \varphi(M')=\T\setminus\{\varphi(t_0)\}.
\]
The right-hand side of this equality is not closed, since the circle has no isolated points. This contradiction shows that $M$ is a nonempty closed subset of $K$ without isolated points. Thus $K$ is non-scattered.

\indent\ProofStep{3}{Sufficiency for attainment of $\mu=2$.}
Suppose that $K$ is non-scattered. Choose a nonempty closed subset $M\subseteq K$ without isolated points. We first construct a closed subset $L\subseteq M$ and a continuous surjection $\varphi:L\to\T$. In this construction, open sets and closures are taken relative to $M$.

Start with $U_{\varnothing}=M$. For each finite binary word $s$, the nonempty open set $U_s$ contains two distinct points. Separate them by disjoint open neighborhoods in $U_s$ and shrink these neighborhoods using regularity of the compact Hausdorff space $M$. This gives nonempty open sets $U_{s0},U_{s1}$ such that
\[
 \overline{U_{s0}}\cup\overline{U_{s1}}\subseteq U_s,
 \qquad
 \overline{U_{s0}}\cap\overline{U_{s1}}=\varnothing.
\]
Iterate this construction and set
\[
 L_m=\bigcup_{s\in\{0,1\}^m}\overline{U_s},
 \qquad L=\bigcap_{m=1}^{\infty}L_m.
\]
The sets $L_m$ are nested, nonempty and compact, so $L$ is nonempty and closed in $K$. The closures at a given level are pairwise disjoint, and each child has closure contained in its parent. Thus every $t\in L$ determines a unique sequence $b=(b_j)_{j\ge1}$ such that $t\in\overline{U_{b_1\cdots b_m}}$ for all $m\ge1$. Denote this map by
\[
 B:L\longrightarrow\{0,1\}^{\mathbb N},\qquad B(t)=b.
\]
For a word $s$ of length $m$, the preimage under $B$ of the cylinder of sequences beginning with $s$ is $L\cap\overline{U_s}$. At each level these preimages form a finite partition of $L$ into closed sets, so each is also open in $L$. These cylinders form a basis for the product topology, proving continuity of $B$. Conversely, for any sequence $b$, the nested nonempty compact sets $\overline{U_{b_1\cdots b_m}}$ have nonempty intersection. Every point of this intersection lies in $L$ and maps to $b$, so $B$ is onto (see~\cite[p.~213, Lemma~2]{PS} for this construction of a continuous surjection from clopen partitions).

Define
\[
 h(b)=\sum_{j=1}^{\infty}b_j2^{-j},\qquad
 \varphi(t)=\exp\bigl(2\pi \iu\,h(B(t))\bigr).
\]
The partial sums are continuous and the tail after $m$ terms is bounded by $2^{-m}$ uniformly in $b$. Hence $h$ is continuous. Binary expansions give $h(\{0,1\}^{\mathbb N})=[0,1]$, with the constant sequence of ones mapping to $1$. Thus $\varphi$ maps $L$ continuously onto $\T$.

Since $L$ is closed in the normal space $K$, the Tietze extension theorem~\cite[p.~122, Theorem~4.16]{FollandRA} gives continuous real-valued extensions $u,v$ of the real and imaginary parts of $\varphi$, respectively. Composing with the radial retraction onto the closed unit disk, set
\[
 g(t)=\frac{u(t)+\iu v(t)}{\max\{1,|u(t)+\iu v(t)|\}}
 \qquad(t\in K).
\]
Then $g\in C(K)$, $|g|\le1$, and $g|_L=\varphi$. Fix $e\in S_E$ and set $F(t)=e$ and $G(t)=g(t)e$. Since $|g|=1$ on the nonempty set $L$, we have $\|F\|_\infty=1$ and $\|G\|_\infty=\max_{t\in K}|g(t)|=1$. Given $\zeta\in\T$, choose $t\in L$ with $g(t)=\bar\zeta$ by surjectivity. Then
\[
\begin{aligned}
 \|F(t)+\zeta G(t)\|_E
 &=\|e+\zeta\bar\zeta e\|_E=\|2e\|_E=2,\\
 2&\le\max_{s\in K}\|F(s)+\zeta G(s)\|_E
 =\|F+\zeta G\|_\infty\le 2.
 \end{aligned}
\]
Thus $\min_{\zeta\in\T}\|F+\zeta G\|_\infty=2=\mu(X)$, so $(F,G)$ attains $\mu(X)$. Together with Step~2, this proves the asserted equivalence.
\end{proof}

For $C([0,1])$, the pair $1,e^{2\pi \iu t}$ attains $\mu=2$. For the space $c=C(\mathbb N\cup\{\infty\})$ of convergent sequences, the one-point compactification of $\mathbb N$ is scattered, so no unit pair attains $\mu=2$. For $c_0$ one still has $(\lambda,\mu)=(1,2)$ by its finite coordinate inclusions. Every nonzero sequence in $c_0$ attains its supremum norm at some coordinate. Thus attainment of $\mu=2$ would require, for each phase, a coordinate at which both entries have modulus one and align after multiplication of the second by that phase. Only finitely many coordinates of a $c_0$ pair can have modulus one, and each accounts for at most one phase. By contrast, in $\ell_\infty$ the sequences $x_j=1$ and $y_j=e^{2\pi \iu  j\alpha}$, where $\alpha$ is irrational, satisfy $\|x+\zeta y\|_\infty=2$ for every $\zeta$ by density.

The first even-power case left undecided by the two-summand formula, the diagonal formula and the threshold result is $\mu(\ell_8^3)$. For the uniform measure on the cube roots of unity, only the frequencies $0,\pm3$ in \eqref{eq:bin} survive averaging. Hence $P_\nu(t)=70-16\cos(3t)$. Combining this example with Theorem~\ref{th:blocks} and Corollary~\ref{cor:sharpblock} gives $54\le\mu(\ell_8^3)^8<68$. For $1<p<\infty$ with $p$ not an even integer, it remains to determine whether $n^{p+1}\Delta_{p,n}$ has a limit and, if so, whether the regular rules give its value.
\end{document}